\documentclass[11pt,a4paper]{article}

\usepackage{epsf,epsfig,amsfonts,amsgen,amsmath,amstext,amsbsy,amsopn,amsthm
}
\usepackage{amsmath,empheq}
\usepackage{amsmath,amssymb}
\usepackage{graphicx}
 \usepackage{tikz}
\usepackage{caption}
\usepackage{amsmath,times,mathptmx}
\usepackage{enumitem}
\usepackage{amsfonts,amsthm,amssymb}
\usepackage{amsfonts}
\usepackage{graphics}
\usepackage{latexsym,bm}
\usepackage{amsfonts,amsthm,amssymb,bbding}
\usepackage{indentfirst}
\usepackage{graphicx}
\usepackage{color}
\usepackage[colorlinks=true,anchorcolor=blue,filecolor=blue,linkcolor=blue,urlcolor=blue,citecolor=blue]{hyperref}
\usepackage{float}
\usepackage{tikz}
\usepackage{amsthm}
\usepackage{empheq}
\usepackage{cite}
\DeclareMathAlphabet{\mathcal}{OMS}{cmsy}{m}{n}
\DeclareSymbolFont{largesymbols}{OMX}{cmex}{m}{n}
\allowdisplaybreaks[4]
\usepackage{moresize}

\newtheorem{thm}{Theorem}

\newtheorem{lemma}{Lemma}
\newtheorem{false statement}{False statement}

\newtheorem{fact}{Fact}

\theoremstyle{definition}

\newtheorem{claim}{Claim}

\theoremstyle{plain}
\theoremstyle{definition}

\newtheorem{problem}{Problem}

\DeclareSymbolFont{CfourSigma}{OML}{cmm}{m}{it}
\SetSymbolFont{CfourSigma}{bold}{OML}{cmm}{b}{it}
\DeclareMathSymbol{\sigma}{\mathord}{CfourSigma}{"1B}

\begin{document}
\title{On the maximal index of $\mathcal K_{t,t}^{-}$-free unbalanced signed graphs of prescribed size
\footnote{Supported by Tianshan Talent Training Program (No. 2024TSYCCX0013),
	Natural Science Foundation of Xinjiang Uygur Autonomous Region (No. 2024D01C41),
	The Basic scientific research in universities of Xinjiang
	Uygur Autonomous Region (XJEDU2025P001) and NSFC (No. 12361071).}}
	\author{{Zhihui Yang, Dan Li\thanks{Corresponding author. E-mail: ldxjedu@163.com.}, Yuanyuan Chen}\\
{\footnotesize College of Mathematics and Systems Science, Xinjiang University, Urumqi 830046, China}}
\date{}

\maketitle {\flushleft\large\bf Abstract:}
The extremal problem of determining the graphs with maximum spectral radius
among all graphs with a prescribed number of edges was resolved by Rowlinson
[Linear Algebra Appl. 110 (1988) 43--53].
Zhai, Lin and Shu [European J. Combin. 95 (2021) 103322] determined
the maximum spectral radius of $K_{2,t}$-free graphs of sufficiently
large prescribed size for $t\ge3$.
Recently, Fang, Lin and Zhai [Discrete Math. 349 (2026) 115299]
extended this result to $K_{s,t}$-free graphs for all fixed integers
$2\le s\le t$.
The index of a signed graph is the largest eigenvalue of its adjacency matrix.
For $2\le s\le t$, let $\mathcal K_{s,t}^{-}$ be the family of all
unbalanced signed graphs with underlying graph $K_{s,t}$.
A signed graph is $\mathcal K_{s,t}^{-}$-free if it contains no member
of this family as a signed subgraph.
Wang, Peng and Hou [Discrete Math. 349 (2026) 114871] determined
the maximum index over all unbalanced signed graphs with a prescribed
number of edges and characterized the extremal signed graphs.
In this paper, we determine the maximum index among all $\mathcal K_{t,t}^{-}$-free unbalanced signed graphs with $m$ edges, where $m\ge3$ and $t\ge3$.
Up to switching isomorphism and the deletion of isolated vertices,
there are at most two such extremal signed graphs.

\vspace{0.1cm}
\begin{flushleft}
\end{flushleft}

\section{Introduction}
Throughout this paper, we consider finite, undirected, simple graphs.
Let $G=(V(G),E(G))$ be a graph with vertex set $V(G)$ and edge set $E(G)$.
The order and size of $G$ are $|V(G)|$ and $|E(G)|$, respectively.
For $U\subseteq V(G)$, the induced subgraph $G[U]$ has vertex set $U$ and
contains precisely the edges of $G$ with both endpoints in $U$. A signed graph $\Gamma=(G,\sigma)$ consists of an underlying graph $G$ and
a sign function $\sigma:E(G)\to\{+1,-1\}$.
An edge $e$ is positive if $\sigma(e)=+1$ and negative if $\sigma(e)=-1$.
The sign $\sigma(C)$ of a cycle $C$ is the product of its edge signs.
Thus $C$ is positive if it contains an even number of negative edges
and negative otherwise. A signed graph is balanced if it contains no
negative cycles and unbalanced otherwise.
The all-positive signed graph with underlying graph $G$ is denoted by $(G,+)$.
For $U\subseteq V(G)$, the operation that reverses the signs of all edges
between $U$ and $V(G)\setminus U$ is called switching with respect to $U$.
Two signed graphs are switching equivalent if one is obtained from the other
by a sequence of switching operations. They are switching isomorphic if
one is isomorphic to a switching of the other.
The adjacency matrix of $\Gamma$ is $A(\Gamma)=(a_{uv})$, where
$a_{uv}=\sigma(uv)$ if $uv\in E(G)$ and $a_{uv}=0$ otherwise.
The largest eigenvalue of $A(\Gamma)$, denoted by $\lambda_1(\Gamma)$,
is called the index of $\Gamma$.
For an ordinary graph $G$, its spectral radius is
$\rho(G)=\max_i|\lambda_i(G)|=\lambda_1(G)$.
Switching preserves the spectrum and the sign of every cycle.
Degrees and neighborhoods in a signed graph refer to its underlying graph.
The neighborhood of a vertex $v$ is denoted by $N_G(v)$, and its degree is
$d_G(v)=|N_G(v)|$.
For a signed graph $\Gamma=(G,\sigma)$, the positive and negative
neighborhoods of $v$ are
$N^+_\Gamma(v)=\{w\in N_G(v):\sigma(vw)=+1\}$ and
$N^-_\Gamma(v)=\{w\in N_G(v):\sigma(vw)=-1\}$, respectively.
When the graph is clear, we omit the subscript and write $N(v)$,
$d(v)$, $N^+(v)$ and $N^-(v)$. We write $N[v]=N(v)\cup\{v\}$
for the closed neighborhood of $v$.
For a signed graph $\Gamma$ and $U\subseteq V(\Gamma)$, let $\Gamma[U]$
denote the signed subgraph induced by $U$, with edge signs inherited
from $\Gamma$. Write $\Gamma-U=\Gamma[V(\Gamma)\setminus U]$ and
$\Gamma-v=\Gamma-\{v\}$.
The basic theory of signed graphs goes back to Harary \cite{Harary} and
Zaslavsky \cite{Zaslavsky,ZaslavskyMatrices}.
Related spectral problems were surveyed by Belardo, Cioab\u{a}, Koolen and
Wang \cite{BelardoSurvey}.

Let $\mathcal F$ be a family of graphs. A graph is $\mathcal F$-free if it
contains no member of $\mathcal F$ as a subgraph.
The classical spectral Tur\'an problem asks for the maximum spectral radius
of an $\mathcal F$-free graph of prescribed order.
The edge-spectral Tur\'an-type problem asks the same question for graphs
of prescribed size.
Brualdi and Hoffman \cite{BrualdiHoffman} considered the problem of maximizing
the spectral radius of a $(0,1)$-matrix with a prescribed number of ones.
Friedland \cite{Friedland85,Friedland88} obtained related bounds and extremal
results, and Rowlinson \cite{Rowlinson} characterized the graphs of maximum
spectral radius for a prescribed number of edges.
Spectral Tur\'an problems for cycles and complete bipartite graphs were
studied by Nikiforov \cite{NikiforovC4,NikiforovKST}, Zhai, Lin and Shu
\cite{ZhaiLinShu}, and Fang, Lin and Zhai \cite{FangLinZhai}.
For a survey of classical extremal problems with
bipartite forbidden subgraphs, see F\"uredi and Simonovits \cite{FurediSimonovits}.
The spectral theory of signed graphs has been studied from various
perspectives \cite{Stanic,BrunettiStanic,KoledinStanic,GhorbaniMajidi}.
For a family $\mathcal F$ of signed graphs, a signed graph is
$\mathcal F$-free if it contains no member of $\mathcal F$ as a signed
subgraph. Let $C_k^-$ denote a negative cycle of length $k$ up to
switching isomorphism. For $r\ge3$ and $2\le s\le t$, let
$\mathcal K_r^-$ and $\mathcal K_{s,t}^-$ denote the families of all
unbalanced signed graphs with underlying graphs $K_r$ and $K_{s,t}$,
respectively. For unbalanced signed graphs of prescribed order $n$, spectral
Tur\'an-type results have been obtained for forbidden 
$C_3^-$ \cite{WangHouLi}, $C_4^-$ \cite{WangLin},
$C_{2k+1}^-$ for $3\le k\le(n-11)/10$ \cite{WangHouHuang},
and $C_k^-$ for $4\le k\le\lfloor n/3\rfloor+1$
\cite{XiongHouCycles}.
Related results have also been established for the forbidden families
$\mathcal K_4^-$ \cite{ChenYuan},
$\mathcal K_{r+1}^-$ \cite{XiongHou},
$\mathcal K_{3,3}^-$ \cite{QinLi} and
$\mathcal K_{s,t}^-$ \cite{WangBelardo}.
Fewer results are known for signed graphs of prescribed size.
Wang, Peng and Hou \cite{WangPengHou} characterized the unbalanced
signed graphs of prescribed size with maximum index.
Inspired by the above result, it is natural to ask the following question.
\begin{problem}\label{problem}
	For $m\ge3$ and $2\le s\le t$, what is the maximum index over all
	$\mathcal K_{s,t}^{-}$-free unbalanced signed graphs with $m$ edges?
\end{problem}

\begin{figure}[H]
	\centering
	\begin{minipage}[t]{0.43\textwidth}
		\centering
		\begin{tikzpicture}[x=1cm,y=1cm,
			scale=0.8, every node/.style={transform shape}, 
			vertex/.style={circle,fill=black,inner sep=1.35pt},
			lab/.style={font=\small,inner sep=1pt},
			positive/.style={line width=0.7pt},
			negative/.style={densely dashed,line width=0.7pt}]
			
			\draw[thick] (0,0) ellipse (0.45cm and 2.0cm);
			
			\node[vertex] (u)  at (0,1.2) {};
			\node[vertex] (up) at (0,0.35) {};
			\node[vertex] (vd) at (0,-1.35) {};
			
			\node[lab,left] at (u)  {$u$};
			\node[lab,left] at (up) {$u'$};
			
			\node[lab] at (0,-0.45) {$\vdots$};
			
			\node[vertex] (upp) at (2.15,1.30) {};
			\node[lab,right] at (upp) {$u''$};
			
			\draw[positive] (u)--(upp);
			\draw[negative] (up)--(upp);
			
			\node[lab] at (0,-2.5) {$(K_d,+)$};
			
			\pgfresetboundingbox
			\path[use as bounding box] (-0.85,-2.50) rectangle (2.65,2.10);
			
		\end{tikzpicture}
		
		\par\vspace{2pt}
		{\small $\Gamma_d'$}
	\end{minipage}\hfill
	\begin{minipage}[t]{0.53\textwidth}
		\centering
		\begin{tikzpicture}[x=1cm,y=1cm,
			scale=0.8, every node/.style={transform shape}, 
			vertex/.style={circle,fill=black,inner sep=1.35pt},
			lab/.style={font=\small,inner sep=1pt},
			positive/.style={line width=0.7pt},
			negative/.style={densely dashed,line width=0.7pt}]
			
			\draw[thick] (0,0) ellipse (0.45cm and 2.0cm);
			
			\node[vertex] (v1) at (0,1.55) {};
			\node[vertex] (v2) at (0,1.05) {};
			\node[vertex] (vb) at (0,0.22) {};
			\node[vertex] (va) at (0,-0.70) {};
			\node[vertex] (vc) at (0,-1.58) {};
			
			\node[lab,left] at (v1) {$v_1$};
			\node[lab,left] at (v2) {$v_2$};
			\node[lab,left] at (vb) {$v_b$};
			\node[lab,left] at (va) {$v_a$};
			\node[lab,left] at (vc) {$v_c$};
			
			\node[lab] at (0,0.75) {$\vdots$};
			\node[lab] at (0,-0.15) {$\vdots$};
			\node[lab] at (0,-1.05) {$\vdots$};
			
			\node[vertex] (x) at (2.15,1.55) {};
			\node[vertex] (y) at (2.15,-0.05) {};
			
			\node[lab,right] at (x) {$u'$};
			\node[lab,right] at (y) {$u''$};
			
			\draw[positive] (x)--(v1) (x)--(v2) (x)--(vb) (x)--(va);
			\draw[positive] (y)--(v1) (y)--(v2) (y)--(vb);
			\draw[negative] (x)--(y);
			
			\node[lab] at (0,-2.5) {$(K_c,+)$};
			
			\pgfresetboundingbox
			\path[use as bounding box] (-0.85,-2.50) rectangle (2.65,2.10);
		\end{tikzpicture}
		
		\par\vspace{2pt}
		{\small $\Gamma_{c,a,b}$}
	\end{minipage}
	
	\caption{The signed graphs $\Gamma_d'$ and $\Gamma_{c,a,b}$.}
	\label{Fig1}
\end{figure}
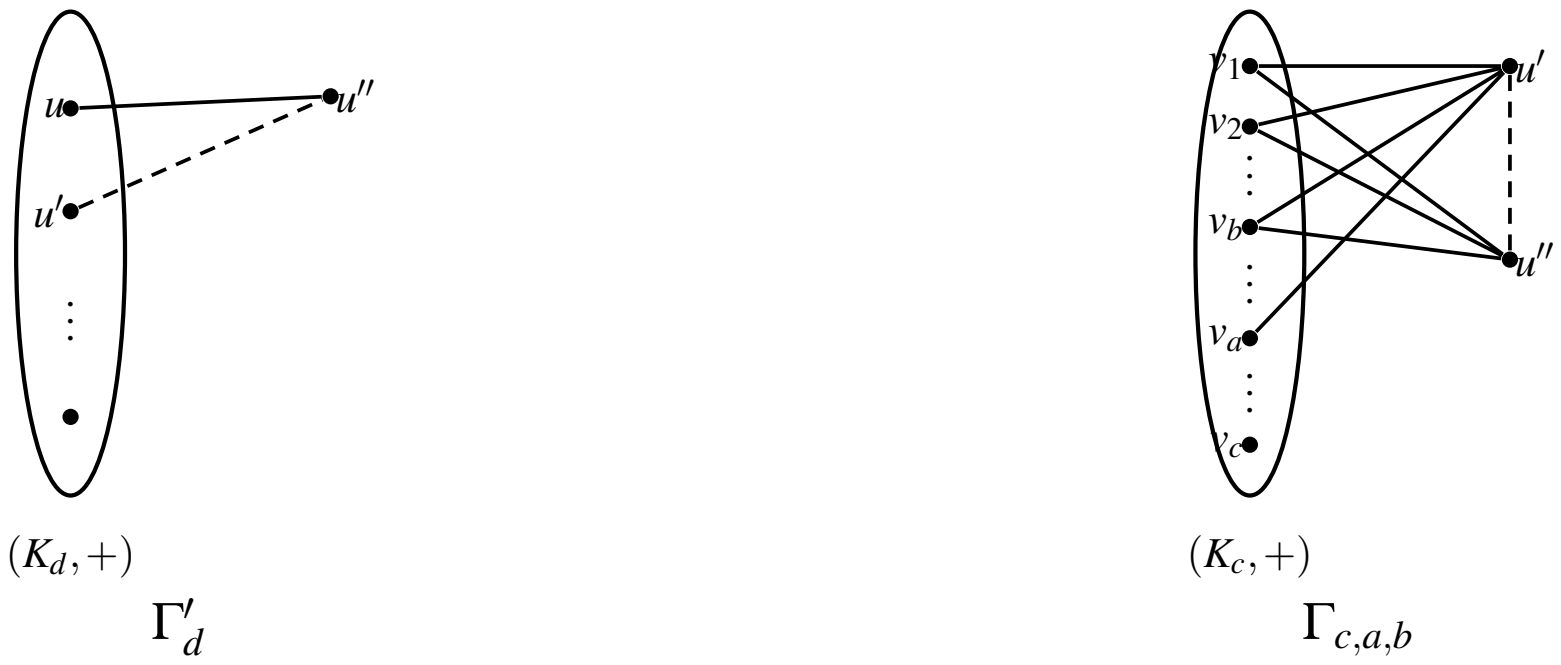

In our previous work \cite{YangLiChen}, we settled the case $s=t=2$. In this paper, we consider the case $s=t\ge3$. Let $\mathcal F_{m,t}=\{\Gamma:|E(\Gamma)|=m,\ \Gamma\text{ is unbalanced and }
\mathcal K_{t,t}^{-}\text{-free}\}.
$
A signed graph $\Gamma\in\mathcal F_{m,t}$ is called an extremal signed
graph if it attains the maximum index over $\mathcal F_{m,t}$.
Isolated vertices are allowed.
Observe that if a signed graph has exactly one negative edge and one
endpoint of that edge has degree two, then it is
$\mathcal K_{t,t}^{-}$-free for $t\ge3$.
For $c\ge1$ and $1\le b\le a\le c$, let $\Gamma_{c,a,b}$ be obtained from
$(K_c,+)$, with vertices $v_1,\ldots,v_c$, by adding two vertices $u',u''$,
the positive edges $u'v_i$ for $1\le i\le a$ and $u''v_i$
for $1\le i\le b$, and the negative edge $u'u''$.
Then
$
|E(\Gamma_{c,a,b})|=\binom c2+a+b+1
\ \text{and}\
N^+(u'')\subseteq N^+(u').
$
The triangle induced by $\{u',u'',v_1\}$ is negative, so
$\Gamma_{c,a,b}$ is unbalanced.
For $d\ge2$, let $\Gamma_d'$ be obtained from $(K_d,+)$ by adding
a vertex $u''$, the positive edge $uu''$, and the negative edge
$u'u''$, where $u,u'$ are distinct vertices of $K_d$. Then
$
|E(\Gamma_d')|=\binom d2+2
\ \text{and}\
\Gamma_d'$ is switching isomorphic to $\Gamma_{d-1,d-1,1}.
$
The triangle induced by $\{u,u',u''\}$ is negative, and
$d_{\Gamma_d'}(u'')=2<t$. Hence $\Gamma_d'\in\mathcal F_{\binom d2+2,t}$.
These constructions are shown in Figure~\ref{Fig1}, where dashed lines represent negative edges.

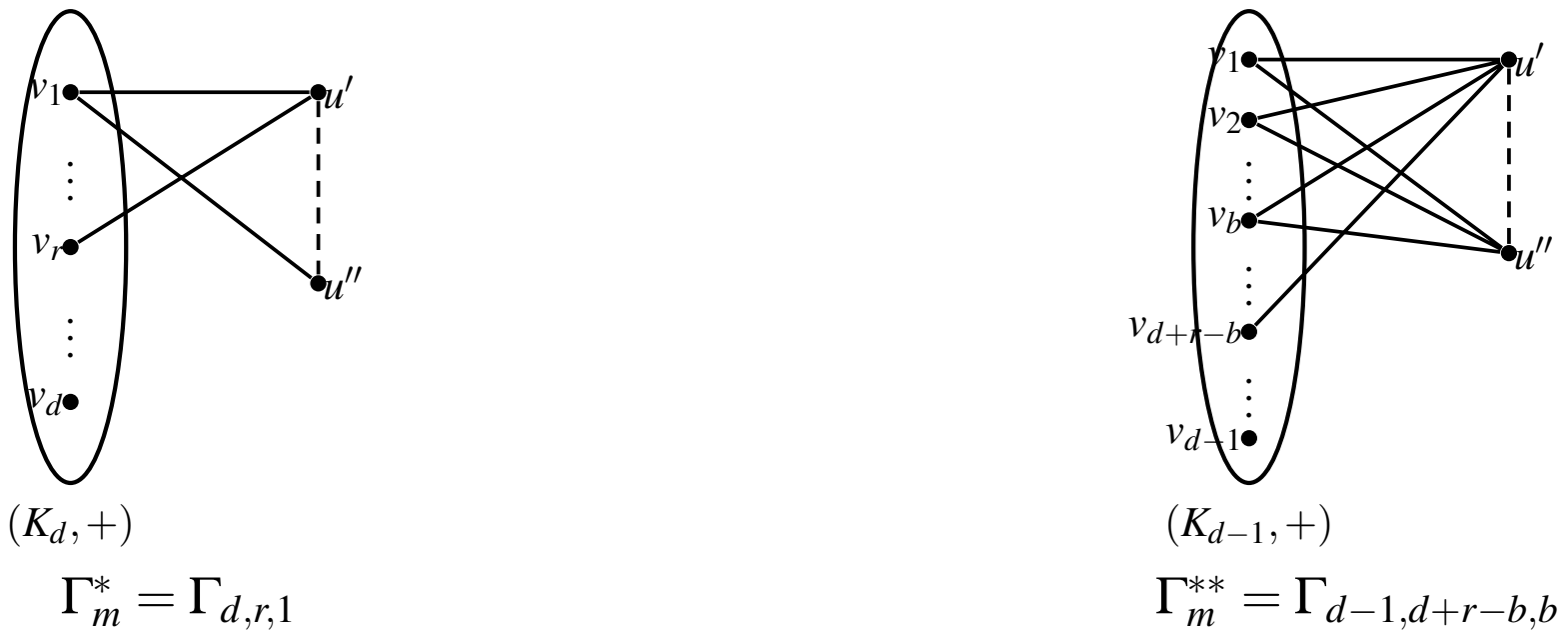
\begin{figure}[H]
	\centering
	\begin{minipage}[t]{0.43\textwidth}
		\centering
		\begin{tikzpicture}[x=1cm,y=1cm,
			scale=0.8, every node/.style={transform shape},
			vertex/.style={circle,fill=black,inner sep=1.35pt},
			lab/.style={font=\small,inner sep=1pt},
			positive/.style={line width=0.7pt},
			negative/.style={densely dashed,line width=0.7pt}]
			\draw[thick] (0,0) ellipse (0.46cm and 1.95cm);
			\node[vertex] (v1) at (0,1.28) {};
			\node[vertex] (vr) at (0,0) {};
			\node[vertex] (vd) at (0,-1.28) {};
			\node[lab,left] at (v1) {$v_1$};
			\node[lab,left] at (vr) {$v_r$};
			\node[lab,left] at (vd) {$v_d$};
			\node[lab] at (0,0.65) {$\vdots$};
			\node[lab] at (0,-0.65) {$\vdots$};
			\node[vertex] (x) at (2.05,1.28) {};
			\node[vertex] (y) at (2.05,-0.30) {};
			\node[lab,right] at (x) {$u'$};
			\node[lab,right] at (y) {$u''$};
			\draw[positive] (x)--(v1) (x)--(vr) (y)--(v1);
			\draw[negative] (x)--(y);
			\node[lab] at (0,-2.3) {$(K_d,+)$};
			
			\pgfresetboundingbox
			\path[use as bounding box] (-0.85,-2.50) rectangle (2.65,2.10);
		\end{tikzpicture}
		\par\small $\Gamma_m^*=\Gamma_{d,r,1}$
	\end{minipage}\hfill
	\begin{minipage}[t]{0.53\textwidth}
		\centering
		\begin{tikzpicture}[x=1cm,y=1cm,
			scale=0.8, every node/.style={transform shape},
			vertex/.style={circle,fill=black,inner sep=1.35pt},
			lab/.style={font=\small,inner sep=1pt},
			positive/.style={line width=0.7pt},
			negative/.style={densely dashed,line width=0.7pt}]
			\draw[thick] (0,0) ellipse (0.46cm and 1.95cm);
			\node[vertex] (v1) at (0,1.55) {};
			\node[vertex] (v2) at (0,1.05) {};
			\node[vertex] (vb) at (0,0.22) {};
			\node[vertex] (va) at (0,-0.70) {};
			\node[vertex] (vc) at (0,-1.58) {};
			\node[lab,left] at (v1) {$v_1$};
			\node[lab,left] at (v2) {$v_2$};
			\node[lab,left] at (vb) {$v_b$};
			\node[lab,left] at (va) {$v_{d+r-b}$};
			\node[lab,left] at (vc) {$v_{d-1}$};
			\node[lab] at (0,0.65) {$\vdots$};
			\node[lab] at (0,-0.22) {$\vdots$};
			\node[lab] at (0,-1.14) {$\vdots$};
			\node[vertex] (x) at (2.15,1.55) {};
			\node[vertex] (y) at (2.15,-0.05) {};
			\node[lab,right] at (x) {$u'$};
			\node[lab,right] at (y) {$u''$};
			\draw[positive] (x)--(v1) (x)--(v2) (x)--(vb) (x)--(va);
			\draw[positive] (y)--(v1) (y)--(v2) (y)--(vb);
			\draw[negative] (x)--(y);
			\node[lab] at (0,-2.3) {$(K_{d-1},+)$};
			
			\pgfresetboundingbox
			\path[use as bounding box] (-0.85,-2.50) rectangle (2.65,2.10);
		\end{tikzpicture}
		\par\small $\Gamma_m^{**}=\Gamma_{d-1,d+r-b,b}$
	\end{minipage}
	\caption{The signed graphs $\Gamma_m^{*}$ and $\Gamma_m^{**}$.}
	\label{Fig2}
\end{figure}

Suppose that $m-2=\binom d2+r$ with $1\le r\le d-1$.
Set $\Gamma_m^*=\Gamma_{d,r,1}$ and
$\lambda^*=\lambda_1(\Gamma_m^*)$. Let $b$ be the smallest integer satisfying $
b\ge r+1
\ \text{and}\
\bigl(b\le t-2\ \text{or}\ b\ge d+r-2t+3\bigr).$
When $b\le\lfloor(d+r)/2\rfloor$, we also set
$\Gamma_m^{**}=\Gamma_{d-1,d+r-b,b}$.
Figure~\ref{Fig2} illustrates the two constructions.

To compare the indices of $\Gamma_m^*$ and $\Gamma_m^{**}$, we use
the following polynomial. For $c\ge2$, define
\begin{equation}\tag{1}
	\begin{aligned}
		f_{c,a,b}(x)&=(x^2-1)(x+1)^2(x-c+1)-x(x+1)\bigl((x-c+1)(a+b)+a^2+b^2\bigr)\\
		&+b(x-c+1+a)\bigl(2(x+1)+a-b\bigr).
	\end{aligned}
\end{equation}

\begin{theorem}\label{thm1}
Let $m\ge3$ and $t\ge3$ be integers. Write $m-2=\binom d2+r$, where
$d\ge2$ and $0\le r\le d-1$ are uniquely determined integers.
A signed graph $\Gamma\in\mathcal F_{m,t}$ attains the maximum index
if and only if it satisfies the condition in the applicable case below.

	\begin{enumerate}[label=(\roman*)]
		\item If $r=0$, then $\Gamma$ is switching isomorphic to $\Gamma_d' \cup r_0K_1$ for some integer $r_0\ge 0$.
		\item If $1\le r\le d-1$ and $b>\lfloor(d+r)/2\rfloor$, then $\Gamma$ is switching isomorphic to $\Gamma_m^* \cup r_0K_1$ for some integer $r_0\ge 0$.
		\item If $1\le r\le d-1$ and $b\le\lfloor(d+r)/2\rfloor$, then the following alternatives apply.
		\begin{enumerate}[label=(\alph*)]
			\item If $f_{d-1,d+r-b,b}(\lambda^*)>0$, then $\Gamma$ is switching isomorphic to $\Gamma_m^* \cup r_0K_1$ for some integer $r_0\ge 0$.
			\item If $f_{d-1,d+r-b,b}(\lambda^*)<0$, then $\Gamma$ is switching isomorphic to $\Gamma_m^{**} \cup r_0K_1$ for some integer $r_0\ge 0$.
			\item If $f_{d-1,d+r-b,b}(\lambda^*)=0$, then $\Gamma$ is switching isomorphic to $\Gamma_m^* \cup r_0K_1$ or $\Gamma_m^{**} \cup r_0K_1$ for some integer $r_0\ge 0$.
		\end{enumerate}
	\end{enumerate}
\end{theorem}

The remainder of this paper is organized as follows. Section~2 presents the
preliminary results and determines which admissible signed graphs
$\Gamma_{c,a,b}$ attain the maximum index. In Section~3, we prove
Theorem~\ref{thm1} by showing that every extremal graph has this
form up to switching isomorphism and isolated vertices.

\section{Preliminaries}
Let $I$ be the identity matrix and $J$ be the
all-ones matrix. Let $\mathbf e_v$ be the standard basis vector corresponding
to $v$. Write $\mathbf1$ for the all-ones column vector of appropriate order.
\begin{lemma}\cite{Stanic2018}\label{lemma1}.
Let $\Gamma$ be a signed graph. Then there exists a signed graph
$\widetilde\Gamma$ switching equivalent to $\Gamma$ such that
$A(\widetilde\Gamma)$ has a nonnegative unit eigenvector corresponding to
$\lambda_1(A(\widetilde\Gamma))$.
\end{lemma}
Let $H_{d,0}=K_d$. For $1\le r\le d-1$, let $H_{d,r}$ be obtained from $K_d$ by adding a vertex adjacent to exactly $r$ vertices of $K_d$.

\begin{lemma}\cite{Rowlinson}\label{lemma2}.
Let $\rho_m=\max\{\rho(G):|E(G)|=m\}$ for $m\ge0$.
If $m=\binom d2+r$, where $0\le r\le d-1$, then
$\rho_m=\rho(H_{d,r})$.
\end{lemma}

\begin{lemma}\cite{BrouwerHaemers}\label{lemma3}.
Let $T$ be an irreducible nonnegative matrix. Then $\rho(T)$ has a
positive eigenvector, and every nonnegative nonzero left or right
eigenvector of $T$ corresponds to $\rho(T)$.
\end{lemma}

\begin{lemma}\cite{HornJohnson}\label{lemma4}.
Let
$
M=\begin{pmatrix}P&R\\ R^T&S\end{pmatrix}$
be a real symmetric matrix, where $P$ and $S$ are square matrices.
If $P$ is positive definite, then the block matrix $M$ is positive
 definite (respectively, positive semidefinite) if and only if
 $S-R^TP^{-1}R$ is positive definite (respectively, positive semidefinite).
 Moreover,
$
\det(M)=\det(P)\det\left(S-R^TP^{-1}R\right).$
\end{lemma}

\begin{lemma}\cite{XiongHou}\label{lemma5}.
	Let $\Gamma=(G,\sigma)$ be a signed graph with a nonnegative unit eigenvector
	$\mathbf x=(x_1,x_2,\dots,x_n)^T$ corresponding to the largest eigenvalue $\lambda_1(A(\Gamma))$. Here $x_i$ corresponds to the vertex $v_i$ for $1\le i\le n$. If we perform one of the following perturbations in $\Gamma$:
	\begin{enumerate}[label=(\roman*)]
		\item Adding some positive edges;
		\item Removing some negative edges;
		\item Reversing the signs of some negative edges,
	\end{enumerate}
	\noindent resulting in a new signed graph $\widetilde\Gamma$, then $\lambda_1(A(\widetilde\Gamma))\ge \lambda_1(A(\Gamma))$. The equality holds only if the entries of $\mathbf x$ corresponding to the endpoints of these edges are all zeros.
	\begin{enumerate}[label=(\roman*),start=4]
		\item If $\widetilde\Gamma$ is obtained from $\Gamma$ by rotating
		a positive edge $v_iv_j$ to a non-edge position $v_iv_k$
		with $x_j\le x_k$, then
		$\lambda_1(A(\widetilde\Gamma))\ge\lambda_1(A(\Gamma))$.
		Equality holds only if $x_i=0$ and $x_j=x_k$.
	\end{enumerate}
\end{lemma}

Let $\mathbb C^n$ denote the space of column vectors with $n$ complex
entries. For $x\in\mathbb C^n$, let $x^*$ denote its conjugate transpose. We next introduce the Courant--Fischer lemma, a variational characterization of the eigenvalues of Hermitian matrices.

\begin{lemma}\cite{Courant,Fischer}\label{lemma6}.
Let $A$ be an $n\times n$ Hermitian matrix with eigenvalues
$\lambda_1(A)\ge\cdots\ge\lambda_n(A)$.
Then for $1\le k\le n$,
\[
\lambda_k(A)
=\max_{\substack{U\subseteq\mathbb C^n\\\dim U=k}}
\min_{\substack{x\in U\\x\ne0}}\frac{x^*Ax}{x^*x}
=\min_{\substack{U\subseteq\mathbb C^n\\\dim U=n-k+1}}
\max_{\substack{x\in U\\x\ne0}}\frac{x^*Ax}{x^*x},
\]
where $U$ ranges over subspaces of the indicated dimension.
For real symmetric $A$, the subspaces and vectors may be taken over $\mathbb R$.
\end{lemma}

Let $\mathbf x=(x_1,\ldots,x_p)$ and $\mathbf y=(y_1,\ldots,y_p)$ be
real vectors with $x_1\le\cdots\le x_p$ and $y_1\le\cdots\le y_p$.
If
$\sum_{j=i}^p x_j\le\sum_{j=i}^p y_j\ (1\le i\le p),$
then $\mathbf x$ is said to be \emph{weakly majorized} by $\mathbf y$,
denoted by $\mathbf x\prec_w\mathbf y$. If, in addition,
$\sum_{i=1}^p x_i=\sum_{i=1}^p y_i$, then $\mathbf x$ is said to be
\emph{majorized} by $\mathbf y$, denoted by $\mathbf x\prec\mathbf y$.

\begin{lemma}\cite{LinNingWu}\label{lemma7}.
	Let $\mathbf x=(x_1,\ldots,x_p)$ and $\mathbf y=(y_1,\ldots,y_p)$ be
	nonnegative vectors whose components are arranged in nondecreasing
	order. If $\mathbf x\prec_w\mathbf y$, then for every real number
	$\alpha>1$,
	$\|\mathbf x\|_\alpha\le\|\mathbf y\|_\alpha$,
	with equality if and only if $\mathbf x=\mathbf y$.
\end{lemma}

\begin{lemma}\label{lemma8}
If $d\ge2$, then $\lambda_1(\Gamma_d')=d-1$.
\end{lemma}
\nopagebreak[4]
\noindent\emph{Proof.}
If $d=2$, then $\Gamma_2'$ is a negative triangle and $\lambda_1(\Gamma_2')=1$.
Suppose $d\ge3$. Set $\lambda=\lambda_1(\Gamma_d')$ and take a nonzero real eigenvector
$\mathbf x$ corresponding to $\lambda$. The eigenvalue equations at $u,u',u''$ are
\[\left\{
\begin{aligned}
	\lambda x_u&=\sum_{w\in V(K_d)\setminus \{u\}
	}x_w+x_{u''},\\
	\lambda x_{u'}&=\sum_{w\in V(K_d)\setminus \{u'\}
	}x_w-x_{u''},\\
	\lambda x_{u''}&=x_u-x_{u'}.
\end{aligned}
\right.\]
The displayed equations yield $(\lambda-1)(\lambda+2)x_{u''}=0.$
Since $\Gamma_d'-u''=(K_d,+)$, we have $\lambda\ge\lambda_1(K_d)=d-1\ge2$ and hence $x_{u''}=0$. Thus
$
(\lambda+1)x_v=\sum_{w\in V(K_d)}x_w
$ for every $v\in V(K_d)$. Hence all the coordinates on $V(K_d)$ are equal.
They are nonzero since $\mathbf x\ne\mathbf 0$ and $x_{u''}=0$.
It follows that $(\lambda+1)x_v=d x_v$ for every $v\in V(K_d)$, so $\lambda=d-1$.\qed

 For $1\le r\le d-1$, write $
\rho^*=\rho(H_{d,r}).$ Recall that $\lambda^*=\lambda_1(\Gamma_m^*)=\lambda_1(\Gamma_{d,r,1})$. For $1\le j\le c$, write
$\mathbf v_j=(\underbrace{1,\ldots,1}_{j},\underbrace{0,\ldots,0}_{c-j})^T
\in\mathbb R^c$, in the order $v_1,\ldots,v_c$.

\begin{lemma}\label{lemma9}
If $d\ge2$ and $1\le r\le d-1$, then
$
d-1<\rho^*<\lambda^*<d.
$
\end{lemma}
\nopagebreak[4]
\noindent\emph{Proof.}
Let $u'$ denote the vertex of $H_{d,r}$ outside the original clique $K_d$.
Label the vertices of $K_d$ as $v_1,\ldots,v_d$ so that
$N_{H_{d,r}}(u')=\{v_1,\ldots,v_r\}$.
In the vertex order $v_1,\ldots,v_d,u'$, set
$\mathbf z=(\underbrace{1,\ldots,1}_{V(K_d)},\underbrace{0}_{u'})^T$.
Then
$
\rho^*\ge\frac{\mathbf z^TA(H_{d,r})\mathbf z}{\mathbf z^T\mathbf z}
=\frac{d(d-1)}d=d-1.$
If $\rho^*=d-1$, then 
$A(H_{d,r})\mathbf z=(d-1)\mathbf z$. However,
$
0=(d-1)z_{u'}=(A(H_{d,r})\mathbf z)_{u'}=r>0,
$
a contradiction. Thus $\rho^*>d-1$.
Because $H_{d,r}$ is connected, by Lemma~\ref{lemma3}, there exists a positive unit Perron vector $\mathbf p=(p_{v_1},\ldots,p_{v_d},p_{u'})^T$ corresponding to $\rho^*$. Let $\mathbf p_{K_d}=\mathbf p|_{V(K_d)}$ denote its restriction to $V(K_d).$ By $A(H_{d,r}) \mathbf p=\rho^*\mathbf p$, we obtain that

\begin{empheq}[left=\empheqlbrace]{align}
	\bigl((\rho^*+1)I_d-J_d\bigr)\mathbf p_{K_d}
	&=\mathbf v_r p_{u'}, \tag{2}\\
	\rho^*p_{u'}
	&=\mathbf v_r^T\mathbf p_{K_d}. \tag{3}
\end{empheq}
 Since $\rho^*>d-1$, the matrix $\bigl((\rho^*+1)I_d-J_d\bigr)$ is invertible and
\[
\bigl((\rho^*+1)I_d-J_d\bigr)^{-1}
=\frac1{\rho^*+1}I_d+
\frac1{(\rho^*+1)(\rho^*+1-d)}J_d.
\]
Using this inverse to solve equation (2) and substituting the result into (3),
 one arrives at
\[
\rho^*=\frac r{\rho^*+1}
+\frac{r^2}{(\rho^*+1)(\rho^*+1-d)}.
\]
Equivalently,
\begin{equation}\tag{4}
\rho^*(\rho^*+1)(\rho^*-d+1)
=r(\rho^*-d+1)+r^2.
\end{equation}
Let $u=v_1\in N_{H_{d,r}}(u')$. The eigenvalue equation at $u$ is
$\rho^*p_u=\sum_{v\in V(K_d)\setminus\{u\}}p_v+p_{u'}$.
Subtracting the equation at $u'$ yields
$
(\rho^*+1)(p_u-p_{u'})
=\sum_{v\in V(K_d)\setminus N(u')}p_v>0
$, so $p_u>p_{u'}$. Set
$
\widetilde{\mathbf p}=
\bigl(\mathbf p_{K_d}^T,
\underbrace{p_{u'}}_{u'},\ \underbrace{0}_{u''}\bigr)^T.$
Then $\widetilde{\mathbf p}^{\,T}\widetilde{\mathbf p}=1$ and
$
\lambda^*\ge
\widetilde{\mathbf p}^{\,T}A(\Gamma_{d,r,1})\widetilde{\mathbf p}
=\mathbf p^TA(H_{d,r})\mathbf p=\rho^*.
$
If $\lambda^*=\rho^*$, then $A(\Gamma_{d,r,1})\widetilde{\mathbf p}=\rho^*\widetilde{\mathbf p} $. However,
$
0=\rho^*\widetilde p_{u''}
=(A(\Gamma_{d,r,1})\widetilde{\mathbf p})_{u''}
=p_u-p_{u'}>0,
$
a contradiction. Thus $\lambda^*>\rho^*$.
Next we show that $\lambda^*<d$.

Note that
\[
A(\Gamma_{d,r,1})=
\begin{pmatrix}A(H_{d,r})&\mathbf w\\\mathbf w^T&0\end{pmatrix},\] and
$
\lambda^* I-A(\Gamma_{d,r,1})
=\begin{pmatrix}
	\lambda^* I-A(H_{d,r})&-\mathbf w\\
	-\mathbf w^T&\lambda^*
\end{pmatrix}
$
is positive semidefinite and singular, where
$\mathbf w=\mathbf e_u-\mathbf e_{u'}.$ Since $\lambda^*>\rho^*>d-1\ge1$,
Lemma~\ref{lemma4} shows that its Schur complement
$
\lambda^* I-A(H_{d,r})-\frac1{\lambda^*}\mathbf w\mathbf w^T
$
is also positive semidefinite and singular. The eigenvalues of this Schur complement are $\lambda^*-\mu$, where
$\mu$ ranges over the eigenvalues of
$A(H_{d,r})+\frac1{\lambda^*}\mathbf w\mathbf w^T$.
Positive semidefiniteness gives $\mu\le\lambda^*$ for every such $\mu$,
and singularity gives equality for some $\mu$. Hence
$\lambda^*=\lambda_1\left(A(H_{d,r})+
\frac1{\lambda^*}\mathbf w\mathbf w^T\right)$.
We have
\[
\left(A(H_{d,r})+\frac1{\lambda^*}\mathbf w\mathbf w^T\right)_{uu'}
=A(H_{d,r})_{uu'}+\frac1{\lambda^*}(\mathbf w\mathbf w^T)_{uu'}
=1-\frac1{\lambda^*}>0.\]
Since all other edges of the connected graph $H_{d,r}$ remain positive,
$A(H_{d,r})+\frac1{\lambda^*}\mathbf w\mathbf w^T$ is nonnegative and
irreducible.
By Lemma~\ref{lemma3}, this irreducible nonnegative matrix has a positive
eigenvector $\mathbf b=(b_{v_1},\ldots,b_{v_d},b_{u'})^T$ corresponding
to $\lambda^*$. 
Since $\mathbf w^T\mathbf1=0$, we have
\[
\begin{aligned}
	\lambda^*\mathbf b^T\mathbf1
	&=\mathbf b^T\left(A(H_{d,r})+
	\frac1{\lambda^*}\mathbf w\mathbf w^T\right)\mathbf1\\
	&=\mathbf b^TA(H_{d,r})\mathbf1\\
	&<d\mathbf b^T\mathbf1,
\end{aligned}
\]
where the strict inequality follows from $\mathbf b>0$,
$d_{H_{d,r}}(v)\le d$ for every $v\in V(H_{d,r})$
and $d_{H_{d,r}}(u')=r<d$.
Thus $\lambda^*<d$.\qed

\begin{lemma}\label{lemma10}
	Let $\Gamma_{c,a,b}$ be the signed graph defined above, and let $m=\binom c2+a+b+1$.
	For $t\ge3$, we have $\Gamma_{c,a,b}\in\mathcal F_{m,t}$ if and only if
	$b\le t-2$ or $a\le2t-3$.
\end{lemma}
\nopagebreak[4]
\noindent\emph{Proof.}
Since $u'u''$ is the unique negative edge of $\Gamma_{c,a,b}$,
any unbalanced signed subgraph with underlying graph $K_{t,t}$
must contain $u'u''$. Its two parts can be written as
$\{u'\}\cup W$ and $\{u''\}\cup U$, where
$U\subseteq N^+(u')$, $W\subseteq N^+(u'')$,
$U\cap W=\varnothing$ and $|U|=|W|=t-1$.
Since $N^+(u'')\subseteq N^+(u')$, we have
$b=|N^+(u'')|\ge |W|=t-1$ and
$a=|N^+(u')|\ge |U\cup W|=2t-2$.
Conversely, if $b\ge t-1$ and $a\ge2t-2$, then all edges between
$\{u',v_1,\ldots,v_{t-1}\}$ and $\{u'',v_t,\ldots,v_{2t-2}\}$
are present. All are positive except for the negative edge $u'u''$.
These edges form an unbalanced signed subgraph with underlying
graph $K_{t,t}$, since $u'u''v_1v_tu'$ is a negative $4$-cycle.
This proves the equivalence.\qed

\begin{lemma}\label{lemma11}
Let $c,a,b$ be integers satisfying $c\ge2$ and $1\le b\le a\le c$. Then
\begin{enumerate}[label=(\roman*)]
\item The characteristic polynomial of $\Gamma_{c,a,b}$ satisfies
\[
(\lambda+1)\det(\lambda I-A(\Gamma_{c,a,b}))
=(\lambda+1)^{c-2}f_{c,a,b}(\lambda).
\]
\item For $\lambda\ge c$,
$
f_{c,a,b}(\lambda)
\begin{cases}
>0, & \lambda > \lambda_1(\Gamma_{c,a,b}),\\
=0, & \lambda = \lambda_1(\Gamma_{c,a,b}),\\
<0, & \lambda < \lambda_1(\Gamma_{c,a,b}).
\end{cases}$
\end{enumerate}
\end{lemma}
\noindent\emph{Proof.}
(i) Order the vertices of $\Gamma_{c,a,b}$ as $v_1,\ldots,v_c,u',u''$. Then we have
\[
\lambda I-A(\Gamma_{c,a,b})=
\begin{pmatrix}
	(\lambda+1)I_c-J_c&-\mathbf v_a&-\mathbf v_b\\
	-\mathbf v_a^T&\lambda&1\\
	-\mathbf v_b^T&1&\lambda
\end{pmatrix}.
\]
If $\lambda \ge c$, then the matrix
$(\lambda+1)I_c-J_c$ is positive definite with inverse
$
\bigl((\lambda+1)I_c-J_c\bigr)^{-1}
=\frac1{\lambda+1}I_c+
\frac1{(\lambda+1)(\lambda-c+1)}J_c.$
Eliminating the block $(\lambda+1)I_c-J_c$ gives the Schur complement
\begin{equation}\tag{5}
	\begin{aligned}
		S(\lambda)
		={}&
		\begin{pmatrix}
			\lambda&1\\
			1&\lambda
		\end{pmatrix}
		-
		\begin{pmatrix}
			\mathbf v_a^T\\
			\mathbf v_b^T
		\end{pmatrix}
		\bigl((\lambda+1)I_c-J_c\bigr)^{-1}
		(\mathbf v_a\ \mathbf v_b)\\
		={}&
		\begin{pmatrix}
			\lambda-\dfrac a{\lambda+1}
			&1-\dfrac b{\lambda+1}\\
			1-\dfrac b{\lambda+1}
			&\lambda-\dfrac b{\lambda+1}
		\end{pmatrix}
		-\frac1{(\lambda+1)(\lambda-c+1)}
		\begin{pmatrix}a\\b\end{pmatrix}(a\ b).
	\end{aligned}
\end{equation}
A direct calculation yields
$
\det S(\lambda)=
\frac{f_{c,a,b}(\lambda)}
{(\lambda+1)^2(\lambda-c+1)}.
$
Therefore, 
\[
\begin{aligned}
	\det(\lambda I-A(\Gamma_{c,a,b}))
	&=\det\bigl((\lambda+1)I_c-J_c\bigr)\det S(\lambda)\\
	&=(\lambda-c+1)(\lambda+1)^{c-1}
	\frac{f_{c,a,b}(\lambda)}
	{(\lambda+1)^2(\lambda-c+1)}\\
	&=(\lambda+1)^{c-3}f_{c,a,b}(\lambda).
\end{aligned}
\]
Multiplying both sides by $\lambda+1$ gives a polynomial identity.
Since it holds for $\lambda\ge c$, it holds for every real $\lambda$.

(ii) If $\lambda\ge c$, then the matrix $\begin{pmatrix}
	\lambda-\dfrac a{\lambda+1}
	&1-\dfrac b{\lambda+1}\\
	1-\dfrac b{\lambda+1}
	&\lambda-\dfrac b{\lambda+1}
\end{pmatrix}$ is positive definite by strict diagonal dominance.
Taking $\mathbf z = (b,-a)^T \neq \mathbf 0$, we obtain
\[
\lambda_1(S(\lambda))
\ge \frac{\mathbf z^T S(\lambda)\mathbf z}{\mathbf z^T \mathbf z}
= \frac{\displaystyle \mathbf z^T
	\begin{pmatrix}
		\lambda - \dfrac{a}{\lambda+1} & 1 - \dfrac{b}{\lambda+1}\\[4pt]
		1 - \dfrac{b}{\lambda+1} & \lambda - \dfrac{b}{\lambda+1}
	\end{pmatrix}
	\mathbf z}
{\mathbf z^T \mathbf z}
> 0.
\]
Hence $S(\lambda)$ has at least one positive eigenvalue.
Moreover, the formula for $\det S(\lambda)$ shows that
$\det S(\lambda)$ and $f_{c,a,b}(\lambda)$ have the same sign.
Since the matrix $(\lambda+1)I_c-J_c$ is positive
definite, we distinguish the following three cases.

If $f_{c,a,b}(\lambda)>0$, then both eigenvalues of
$S(\lambda)$ are positive. Hence $S(\lambda)$ is positive
definite, and the Schur-complement criterion implies that
$\lambda I-A(\Gamma_{c,a,b})$ is positive definite. Therefore,
$
\lambda>\lambda_1(\Gamma_{c,a,b}).
$
If $f_{c,a,b}(\lambda)=0$, then $S(\lambda)$ has one positive
eigenvalue and one zero eigenvalue. Thus $S(\lambda)$ is
positive semidefinite and singular, and so is
$\lambda I-A(\Gamma_{c,a,b})$ by Schur complementation.
Consequently,
$
\lambda=\lambda_1(\Gamma_{c,a,b}).
$
If $f_{c,a,b}(\lambda)<0$, then $S(\lambda)$ has one positive
eigenvalue and one negative eigenvalue. There exists an invertible matrix
$C=\begin{pmatrix}
	I_c & -\big((\lambda+1)I_c-J_c\big)^{-1}B\\
	\mathbf 0 & I_2
\end{pmatrix},$
where $B=(-\mathbf v_a,-\mathbf v_b)$, such that
$
C^T \big(\lambda I-A(\Gamma_{c,a,b})\big)C
=
\begin{pmatrix}
	(\lambda+1)I_c-J_c & \mathbf 0\\
	\mathbf 0 & S(\lambda)
\end{pmatrix}.
$
Thus $\lambda I-A(\Gamma_{c,a,b})$ and the block-diagonal matrix have the same inertia.
Since $(\lambda+1)I_c-J_c$ is positive definite, $\lambda I-A(\Gamma_{c,a,b})$
has exactly one negative eigenvalue and all its other
eigenvalues are positive. In particular,
$
\lambda<\lambda_1(\Gamma_{c,a,b}).
$
These three cases complete the proof of the equivalences in (ii).\qed

Let $m\ge4$ and $t\ge3$ be integers. Suppose that
$m-2=\binom d2+r$, where $d\ge2$ and $1\le r\le d-1$.
For fixed $c$, call an integer $b$ admissible if, with $a=m-1-\binom c2-b$,
we have $1\le b\le a\le c$ and either $b\le t-2$ or $a\le2t-3$.
By Lemma~\ref{lemma10}, these are precisely the values of $b$ for which
$\Gamma_{c,a,b}\in\mathcal F_{m,t}$.
In parts (i) and (ii) of the following lemma, $b$ denotes the least integer
satisfying $b\ge r+1$ and either $b\le t-2$ or $b\ge d+r-2t+3$.

\begin{lemma}\label{lemma12}
	Up to switching isomorphism, the maximizers of the index in the class
	of signed graphs $\Gamma_{c,a,b}\in\mathcal F_{m,t}$ are as follows.
	\begin{enumerate}[label=(\roman*)]
		\item If $b>\lfloor(d+r)/2\rfloor$, then the unique maximizer is
		$\Gamma_m^*$.
		\item If $b\le\lfloor(d+r)/2\rfloor$, then the unique maximizer is
		$\Gamma_m^*$ when $f_{d-1,d+r-b,b}(\lambda^*)>0$ and
		$\Gamma_m^{**}$ when $f_{d-1,d+r-b,b}(\lambda^*)<0$.
		When $f_{d-1,d+r-b,b}(\lambda^*)=0$, $\Gamma_m^*$ and
		$\Gamma_m^{**}$ are the only maximizers.
	\end{enumerate}
\end{lemma}
\nopagebreak[4]
\noindent\emph{Proof.}
We first show that when $c$ and $a+b$ are fixed,
$\lambda_1(\Gamma_{c,a,b})$ strictly decreases as $b$ increases,
without imposing the $\mathcal K_{t,t}^{-}$-free condition.
Suppose that $2\le b\le a<c$. The signed graph $\Gamma_{c,a+1,b-1}$ is obtained
from $\Gamma_{c,a,b}$ by deleting the positive edge $u''v_b$ and
adding the positive edge $u'v_{a+1}$. Clearly,
$|E(\Gamma_{c,a+1,b-1})|=|E(\Gamma_{c,a,b})|$.
By (1), for $x\ge c-1\ge a\ge b$,
\[
\begin{aligned}
	f_{c,a,b}(x)-f_{c,a+1,b-1}(x)
	&=2x(x+1)(a-b)+2(x+b)(x+1-b)\\
	&+(x-c+a-b+2)(2x+a-3b+4)\\
	&>0\ \text{(since $x-c+a-b+2\ge1$ and $2x+a-3b+4\ge4$)}.
\end{aligned}
\]
Since $(K_c,+)$ is an induced signed subgraph of $\Gamma_{c,a,b}$,
we have $\lambda_1(\Gamma_{c,a,b})\ge c-1$.
By Lemma~\ref{lemma11}(i),
$f_{c,a,b}\bigl(\lambda_1(\Gamma_{c,a,b})\bigr)=0$.
It follows that
$
f_{c,a+1,b-1}\bigl(\lambda_1(\Gamma_{c,a,b})\bigr)
<f_{c,a,b}\bigl(\lambda_1(\Gamma_{c,a,b})\bigr)=0.$ By Lemma~\ref{lemma11}\ (i), the characteristic polynomial of
$\Gamma_{c,a+1,b-1}$ is negative at
$\lambda_1(\Gamma_{c,a,b})$ and hence has a larger real zero. Thus
$\lambda_1(\Gamma_{c,a+1,b-1})>\lambda_1(\Gamma_{c,a,b})$.

We now restrict our attention to the signed graphs
$\Gamma_{c,a,b}\in\mathcal F_{m,t}$.
Recall that $1\le b\le a\le c$. By Lemma~\ref{lemma10},
we have $b\le t-2$ or $a\le2t-3$.
The edge count gives
$\binom c2+3\le m=\binom c2+a+b+1\le\binom{c+2}{2}$.
If $c\ge d+1$, then
$m\ge\binom{d+1}{2}+3>\binom d2+(d-1)+2\ge m$, a contradiction.
If $c\le d-2$, then
$m\le\binom d2<\binom d2+r+2=m$, also a contradiction.
Hence $c\in\{d-1,d\}$.
For fixed $c$, we have $a+b=m-1-\binom c2$.
By the strict monotonicity established above, only the least
admissible value of $b$ can yield the maximum index for that $c$.

\medskip
\noindent\textbf{Case 1.} $c=d$.

Here $a+b=r+1$. Since $1\le r\le d-1$ and $1\le t-2$,
the least admissible value of $b$ is $1$. Thus the only candidate
is $\Gamma_m^*=\Gamma_{d,r,1}$.

\medskip
\noindent\textbf{Case 2.} $c=d-1$.

Here $a+b=d+r$. Substituting $a=d+r-b$ into the conditions
$1\le b\le a\le d-1$ and $\bigl(b\le t-2\ \text{or}\ a\le2t-3\bigr)$, we see that
$b$ is admissible if and only if
$r+1\le b\le\left\lfloor\frac{d+r}{2}\right\rfloor
\ \text{and}\
\bigl(b\le t-2\ \text{or}\ b\ge d+r-2t+3\bigr).$
The lower endpoint $r+1$ satisfies the condition in parentheses
if and only if $r\le t-3$ or $d\le2t-2$.
Otherwise, $r\ge t-2$ and $d\ge2t-1$, so
$t-2<r+1<d+r-2t+3$. In this case, every admissible value of $b$
must satisfy $b\ge d+r-2t+3$.
Consequently, the least integer $b\ge r+1$ satisfying
$b\le t-2$ or $b\ge d+r-2t+3$ is given by
\[
b=
\begin{cases}
	r+1, & \text{if } r\le t-3 \text{ or } d\le2t-2,\\
	d+r-2t+3, & \text{if } r\ge t-2 \text{ and } d\ge2t-1.
\end{cases}
\]
If $r\le t-3$ or $d\le2t-2$, then $b=r+1$ and $a=d+r-b=d-1$.
Thus $b\le d+r-b$ if and only if $r\le d-2$.
When $r=d-1$, we have $b=d>\lfloor(d+r)/2\rfloor=d-1$.
Hence Case~2 admits no graph, and $\Gamma_m^*$ is the unique maximizer
by Case~1. When $r\le d-2$, the minimum $b=r+1$ is admissible,
so the only candidate from Case~2 is $\Gamma_{d-1,d-1,r+1}$.
If $r\ge t-2$ and $d\ge2t-1$, then $b=d+r-2t+3$ and
$a=d+r-b=2t-3$. Here $2b-(d+r)=d+r-4t+6$.
If $d+r>4t-6$, then
$b=d+r-2t+3>\lfloor(d+r)/2\rfloor$.
Hence Case~2 admits no graph, and $\Gamma_m^*$ is the unique
maximizer by Case~1.
If $d+r\le4t-6$, then
$b=d+r-2t+3\le\lfloor(d+r)/2\rfloor$,
so the only candidate from Case~2 is
$\Gamma_{d-1,2t-3,d+r-2t+3}$.

This proves (i). For (ii), it remains to compare the indices of $\Gamma_m^*$ and $\Gamma_m^{**}$.
Since $d-1\ge d+r-b\ge b\ge r+1\ge2$ and
$\lambda^*>d-1$ by Lemma~\ref{lemma9}, we can apply
Lemma~\ref{lemma11}(ii) to $\Gamma_m^{**}$ at $\lambda^*$.
If $f_{d-1,d+r-b,b}(\lambda^*)>0$, then
$\lambda_1(\Gamma_m^*)>\lambda_1(\Gamma_m^{**})$, and hence
$\Gamma_m^*$ is the unique maximizer.
If $f_{d-1,d+r-b,b}(\lambda^*)<0$, then
$\lambda_1(\Gamma_m^*)<\lambda_1(\Gamma_m^{**})$, and hence
$\Gamma_m^{**}$ is the unique maximizer.
If $f_{d-1,d+r-b,b}(\lambda^*)=0$, then
$\lambda_1(\Gamma_m^*)=\lambda_1(\Gamma_m^{**})$,
so both graphs attain the maximum index.
Since $\Gamma_m^*$ and $\Gamma_m^{**}$ have orders $d+2$ and
$d+1$, respectively, they are not switching isomorphic.
This proves (ii).\qed

\section{Proof of Theorem \ref{thm1}}

A vertex $v$ of a connected graph $G$ is a cut vertex if the deletion of $v$ increases the number of connected components of $G$.
A graph $G$ with $|V(G)|\ge 3$ is $2$-connected if $G$ is connected and contains no cut vertices. Equivalently, $G$ is $2$-connected if and only if any two distinct vertices of $G$ are joined by two internally vertex-disjoint paths.
For a signed graph $\Gamma=(G,\sigma)$, let
$
E^+(\Gamma)=\{e\in E(G):\sigma(e)=+1\}
$
and
$
E^-(\Gamma)=\{e\in E(G):\sigma(e)=-1\}
$
denote the sets of positive and negative edges of $\Gamma$, respectively.

\medskip
\noindent \emph{\textbf{Proof of Theorem \ref{thm1}}.}
Let $\Gamma=( G,\sigma)\in\mathcal F_{m,t}$ attain the maximum index. If
\(m=3\), then the nontrivial part of every member of
\(\mathcal F_{3,t}\) is a negative triangle, which is switching
isomorphic to both \(\Gamma_{1,1,1}\) and \(\Gamma'_2\). Thus (i) holds
for \(m=3\). Assume \(m\ge4\) henceforth. By Lemma~\ref{lemma1},
there exists a signed graph \(\widetilde\Gamma=( G,\widetilde\sigma)\) switching
equivalent to \(\Gamma\) such that \(A(\widetilde\Gamma)\) has a nonnegative
unit eigenvector \(\mathbf q\) corresponding to \(\lambda_1(\widetilde\Gamma)\).
Set $\lambda=\lambda_1(\widetilde\Gamma)=\lambda_1(\Gamma)$
and let \(q_v\) denote the entry of \(\mathbf q\) corresponding
to \(v\).

\begin{claim}\label{claim1}
Apart from isolated vertices, \(\widetilde\Gamma\) is connected.
\end{claim}
\nopagebreak[1]
\noindent\emph{Proof.}
Otherwise, choose two nontrivial connected components
\(\Gamma_1,\Gamma_2\) such that the restriction
$
\mathbf q_1=\left.\mathbf q\right|_{V(\Gamma_1)}
\ne\mathbf0$ and $
\lambda_1(\Gamma_1)
=\lambda_1(\widetilde\Gamma)
=\lambda.$
Choose \(u\in V(\Gamma_1)\) such that
$q_u=\max_{v\in V(\Gamma_1)}q_v>0,$
and let \(w\in V(\Gamma_2)\). We construct a new signed graph
\(\Gamma'\) from \(\widetilde\Gamma\) by identifying \(u\) and
\(w\) into a single vertex \(x'\). Give each edge of \(\Gamma'\) the
sign of the corresponding edge of \(\widetilde\Gamma\), and denote
the resulting sign function by \(\sigma'\).
Clearly, $|E(\Gamma')|=|E(\widetilde\Gamma)|=m$.
Every negative cycle of $\widetilde\Gamma$ remains a negative cycle in $\Gamma'$.
Since $K_{t,t}$ is $2$-connected, every signed subgraph of $\Gamma'$
with underlying graph $K_{t,t}$ lies in the image of a single original
component. Its edge signs are unchanged, so $\Gamma'\in\mathcal F_{m,t}$.
Extend \(\mathbf q_1\) to a vector
\(\widetilde{\mathbf q}_1
=(\widetilde q_v)_{v\in V(\Gamma')}^T\), where
\(\widetilde q_v=q_v\) for all \(v\in V(\Gamma_1)\setminus\{u\}\),
\(\widetilde q_{x'}=q_u\),
and \(\widetilde q_v=0\) for all other vertices. Then
$
\widetilde{\mathbf q}_1^T\widetilde{\mathbf q}_1
=\mathbf q_1^T\mathbf q_1$
and
\[	\lambda_1(\Gamma')
	\ge
	\frac{
		\widetilde{\mathbf q}_1^TA(\Gamma')
		\widetilde{\mathbf q}_1
	}{
		\widetilde{\mathbf q}_1^T\widetilde{\mathbf q}_1
	}=
	\frac{
		\mathbf q_1^TA(\Gamma_1)\mathbf q_1
	}{
		\mathbf q_1^T\mathbf q_1
	}
	=\lambda.\]
If \(\lambda_1(\Gamma')=\lambda\), then $A(\Gamma')\widetilde{\mathbf q}_1=\lambda \widetilde{\mathbf q}_1$. However, for any
\(z\in N_{\Gamma_2}(w)\), we have
$	0
	=\lambda\widetilde q_z
	=\bigl(A(\Gamma')\widetilde{\mathbf q}_1\bigr)_z
	=
	\sum_{v\in N_{\Gamma'}(z)}
	\sigma'(zv)\widetilde q_v
	=\sigma'(zx')\widetilde q_{x'}
	=\widetilde\sigma(zw)q_u
	\ne0,$
a contradiction. Hence
$
\lambda_1(\Gamma')>\lambda
=\lambda_1(\widetilde\Gamma),$
which contradicts the extremality of \(\widetilde\Gamma\).
Therefore, apart from isolated vertices,
\(\widetilde\Gamma\) is connected.\qed

We henceforth discard isolated vertices from $\widetilde\Gamma$ and its
underlying graph $G$, and retain the same notation. The restriction
of $\mathbf q$ to the remaining vertices is still a unit eigenvector.

\begin{claim}\label{claim2}
	$|E^-(\widetilde\Gamma)|=1.$
\end{claim}
\nopagebreak[4]
\noindent\emph{Proof.}
Choose $w\in V(\widetilde\Gamma)$ such that
$q_w=\max_{v\in V(\widetilde\Gamma)}q_v>0$.
We first assert that every negative edge belongs to every negative
cycle. Otherwise, there exist a negative edge \(uv\) and a negative
cycle $(C,\widetilde\sigma)$ such that $uv\notin E(C)$.
We construct a new signed graph \(\Gamma'\) from
\(\widetilde\Gamma\) by deleting \(uv\) and adding a new positive
pendant edge \(ww'\) with a new vertex \(w'\). Clearly,
$|E(\Gamma')|=|E(\widetilde\Gamma)|=m,$
and the cycle $(C,\widetilde\sigma)$ is still a negative cycle of
\(\Gamma'\). Moreover, the new pendant edge creates neither a
cycle nor a signed subgraph with underlying graph \(K_{t,t}\).
Thus $\Gamma'\in\mathcal F_{m,t}.$ Extend \(\mathbf q\) to a vector
\(\widetilde{\mathbf q}\) on \(V(\Gamma')\) by setting
\(\widetilde q_{w'}=0\) and keeping all other coordinates
unchanged. Then
$
\widetilde{\mathbf q}^{\,T}\widetilde{\mathbf q}
=\mathbf q^T\mathbf q=1$
and
\[\lambda_1(\Gamma')
	\ge
	\widetilde{\mathbf q}^{\,T}
	A(\Gamma')\widetilde{\mathbf q}=
	\mathbf q^TA(\widetilde\Gamma)\mathbf q+2q_uq_v=
	\lambda+2q_uq_v
	\ge\lambda.\]
If \(q_uq_v=0\), then extremality gives \(\lambda_1(\Gamma')=\lambda\).
Equality in the Rayleigh principle yields
$
A(\Gamma')\widetilde{\mathbf q}
=\lambda\widetilde{\mathbf q}.$
However,
$
0=\lambda\widetilde q_{w'}
=\bigl(A(\Gamma')\widetilde{\mathbf q}\bigr)_{w'}
=q_w>0,$
a contradiction. If \(q_uq_v>0\), then
$\lambda_1(\Gamma')>\lambda,$
which also contradicts the extremality of
\(\widetilde\Gamma\). Therefore, every negative edge belongs to
every negative cycle.
Let $(C,\widetilde\sigma)$ be a negative cycle of
\(\widetilde\Gamma\). Then
$E^-(\widetilde\Gamma)\subseteq E(C)$
and
$
(-1)^{|E^-(\widetilde\Gamma)|}
=\widetilde\sigma(C)=-1.$
Hence \(|E^-(\widetilde\Gamma)|\) is odd.
Suppose for a contradiction that $|E^-(\widetilde\Gamma)|\ge3.$
Since \(\mathbf q^T\mathbf q=1\), we have
\[\lambda
	=\mathbf q^TA(\widetilde\Gamma)\mathbf q=
	2\sum_{uv\in E^+(\widetilde\Gamma)}q_uq_v
	-
	2\sum_{uv\in E^-(\widetilde\Gamma)}q_uq_v\le
	2\sum_{uv\in E^+(\widetilde\Gamma)}q_uq_v\le
	\rho_{m-|E^-(\widetilde\Gamma)|}
	\le
	\rho_{m-3}.\]
Now let \(H\) be an ordinary graph with \(m-3\) edges satisfying $\rho(H)=\rho_{m-3},$
and let \(\mathbf z\ge\mathbf0\) be a unit Perron vector of \(H\).
Choose \(a\in V(H)\) such that \(z_a>0\). We construct a new
signed graph \(\Lambda\) from \((H,+)\) by adding two new vertices
\(b,c\), together with the positive edges \(ab,ac\) and the
negative edge \(bc\). Clearly, $|E(\Lambda)|=m,$
and the only cycle involving \(b\) or \(c\) is the negative
triangle induced by \(\{a,b,c\}\). Moreover, the unique negative edge \(bc\) has
both endpoints of degree \(2<t\), so no signed subgraph with
underlying graph \(K_{t,t}\) can contain \(bc\). Thus
$\Lambda\in\mathcal F_{m,t}.$
Extend \(\mathbf z\) to a vector $\widetilde{\mathbf z}$ on \(V(\Lambda)\) by setting $\widetilde z_b=\widetilde z_c=0$
and keeping all other coordinates unchanged. Then
$
\widetilde{\mathbf z}^{\,T}\widetilde{\mathbf z}
=\mathbf z^T\mathbf z=1$
and
$\lambda_1(\Lambda)
	\ge
	\widetilde{\mathbf z}^{\,T}
	A(\Lambda)\widetilde{\mathbf z}=
	\mathbf z^TA(H)\mathbf z
	=\rho_{m-3}.$
If \(\lambda_1(\Lambda)=\rho_{m-3}\), then 	$A(\Lambda)\widetilde{\mathbf z}=\rho_{m-3}\widetilde{\mathbf z}$. However,
$0=\rho_{m-3}\widetilde z_b
=\bigl(A(\Lambda)\widetilde{\mathbf z}\bigr)_b
=z_a>0,$
a contradiction. Hence $\lambda_1(\Lambda)>\rho_{m-3}\ge\lambda
$, contrary to the extremality of
\(\widetilde\Gamma\). Therefore, $|E^-(\widetilde\Gamma)|=1.$\qed

Let $u'u''$ be the unique negative edge, with endpoints labeled so that
$d(u')\ge d(u'')$.
It belongs to a negative cycle, so $d(u'),d(u'')\ge2$ and there is a
path from $u'$ to $u''$ consisting entirely of positive edges.
Let $n=|V(\widetilde\Gamma)|$ and set $F=\widetilde\Gamma-\{u',u''\}$,
$S=N^+_{\widetilde\Gamma}(u')$, $T=N^+_{\widetilde\Gamma}(u'')$ and $Z=S\cap T$.
Write $m-2=\binom d2+r$, where $0\le r\le d-1$.
We first settle the case $r=0$. The following claim proves
Theorem~\ref{thm1}(i) for $m\ge4$,
so the subsequent structural analysis only needs to consider $r\ge1$.

\begin{claim}\label{claim3}
	If $m-2=\binom d2$, then $\lambda=d-1$ and
	$\widetilde\Gamma$ is switching isomorphic to $\Gamma'_d$.
\end{claim}
\nopagebreak[4]
\noindent\emph{Proof.}
By Lemma~\ref{lemma8} and extremality, $\lambda\ge\lambda_1(\Gamma'_d)=d-1$.
Consider walks of length one or two in $\widetilde\Gamma$, with
repeated vertices allowed. The sign of a walk is the product of the
signs of the edges traversed, counted with multiplicity. For each ordered
pair $(w,v)$, cancel positive and negative walks from $w$ to $v$ in pairs,
one of each sign, until all remaining walks have the same sign. Let
$b_{wv}$ be the number of remaining positive walks from $w$ to $v$.
Reversing a walk preserves its length and sign, so $b_{wv}=b_{vw}$.
Multiplying the eigenvalue equation at $w$ by $\lambda$ and substituting
the eigenvalue equation at each $z\in N(w)$ gives the two-step sum for
$\lambda^2q_w$. Adding the equation for $\lambda q_w$, we obtain
\[
(\lambda^2+\lambda)q_w
=\sum_{v\in N(w)}\widetilde\sigma(wv)q_v
+\sum_{z\in N(w)}\sum_{v\in N(z)}
\widetilde\sigma(wz)\widetilde\sigma(zv)q_v.
\]
The two sums count walks of length one and two, respectively, with each
walk weighted by its sign and the coordinate at its terminal vertex.
Each canceled pair of walks contributes zero. Since $\mathbf q$ is
nonnegative, discarding the remaining negative walks gives
$(\lambda^2+\lambda)q_w\le\sum_v b_{wv}q_v$. To obtain the first inequality
in (6), we multiply by $q_w$, sum over $w$ and use $\sum_w q_w^2=1$. The second follows from $2q_wq_v\le q_w^2+q_v^2$ and the
symmetry $b_{wv}=b_{vw}$.
\begin{equation}\tag{6}
	\lambda^2+\lambda
	\le \sum_{w,v}b_{wv}q_wq_v
	\le \sum_w q_w^2\sum_v b_{wv}.
\end{equation}
The difference in the second inequality is
$\frac12\sum_{w,v}b_{wv}(q_w-q_v)^2$, so equality requires
$q_w=q_v$ whenever $b_{wv}>0$.
There are $d(w)$ walks of length one starting at $w$. A walk of length
two first reaches a vertex $z\in N(w)$ and then traverses one of the
$d(z)$ edges incident with $z$. Hence the total number of walks of
these two lengths starting at $w$, before cancellation, is
\begin{equation}\tag{7}
	d(w)+\sum_{z\in N(w)}d(z)
	=\sum_{v\in N[w]}d(v)=2m-\sum_{v\notin N[w]}d(v).
\end{equation}
To obtain $\sum_v b_{wv}$, subtract two walks for each canceled pair
and one for each negative walk that remains unmatched.

\medskip
\noindent\textbf{Case 1.} $w\notin\{u',u''\}$.

If $w$ is adjacent to neither $u'$ nor $u''$, then all walks starting
at $w$ of the two lengths under consideration are positive. Both endpoints
of $u'u''$ lie outside $N[w]$, so (7) gives
$\sum_v b_{wv}=2m-\sum_{v\notin N[w]}d(v)\le2m-d(u')-d(u'')\le2m-4$.
If $w$ is adjacent to both $u'$ and $u''$, then the only negative walks are
$wu'u''$ and $wu''u'$. They are canceled by the positive edges
$wu''$ and $wu'$, respectively, since the endpoints of each pair
agree. The two pairs account for four walks, so (7) gives
$\sum_v b_{wv}=2m-4-\sum_{v\notin N[w]}d(v)\le2m-4$.
Suppose $w$ is adjacent to $u'$ but not to $u''$. The only negative walk is
$wu'u''$. If there is a positive walk of length two from $w$ to
$u''$, the canceled pair accounts for two walks, and (7) gives
$\sum_v b_{wv}=2m-\sum_{v\notin N[w]}d(v)-2\le 2m-2-d(u'')\le 2m-4$, since $u''\notin N[w]$.
Otherwise, take an all-positive $u'$--$u''$ path, and let $z$ be its
penultimate vertex. We have $z\ne w$ since $wu''\notin E(\widetilde\Gamma)$.
If $wz\in E(\widetilde\Gamma)$, then $wzu''$ would be a positive walk of length
two from $w$ to $u''$. Thus $z,u''\notin N[w]$. The walk $wu'u''$
remains unmatched and accounts for one walk. By (7),
$\sum_v b_{wv}=2m-\sum_{v\notin N[w]}d(v)-1\le 2m-1-d(z)-d(u'')\le 2m-5$,
since $z$ is internal to the path and $d(u'')\ge2$.
The subcase where $w$ is adjacent to $u''$ but not to $u'$ follows by interchanging $u'$ and $u''$.

\medskip
\noindent\textbf{Case 2.} $w\in\{u',u''\}$.

Suppose $w=u'$. The negative walks from $u'$ are the edge $u'u''$
and the walks $u'u''v$ with $v\in T$. The walk $u'u''u'$ is positive as it traverses $u'u''$ twice. Thus there are $1+|T|=d(u'')$
negative walks, with distinct terminal vertices. Let
$D=V(\widetilde\Gamma)\setminus N[u']$. For $v\in T$, a positive walk of
length one or two from $u'$ to $v$ exists if and only if $v\in S$ or
$N(v)\cap S\ne\varnothing$.
These alternatives correspond to the positive edge $u'v$ and a
positive walk of length two through a vertex in $N(v)\cap S$,
respectively. Thus $u'u''v$ remains unmatched precisely for
$v\in U=\{v\in T\setminus S:N(v)\cap S=\varnothing\}\subseteq D$.
The edge $u'u''$ can be canceled exactly when a positive
walk $u'zu''$ exists with $z\in S\cap T$.
By (7), the total number of walks of length one or two starting at $u'$ is
$2m-\sum_{v\in D}d(v)$. From this total, subtract all $d(u'')$
negative walks, then subtract one positive walk for each negative walk
that can be canceled. There are $|U|+\mathbf1_{\{S\cap T=\varnothing\}}$
unmatched negative walks, so
\begin{equation}\tag{8}
	\begin{aligned}
		\sum_v b_{u'v}
		&=2m-\sum_{v\in D}d(v)-d(u'')
		-\bigl(d(u'')-|U|-\mathbf1_{\{S\cap T=\varnothing\}}\bigr)\\
		&=2m-2d(u'')-\sum_{v\in D}d(v)
		+|U|+\mathbf1_{\{S\cap T=\varnothing\}}.
	\end{aligned}
\end{equation}
If $S\cap T\ne\varnothing$, then $\sum_{v\in D}d(v)\ge |U|$,
since $U\subseteq D$ and there are no isolated vertices. So $\sum_v b_{u'v}=2m-2d(u'')-\sum_{v\in D}d(v)+|U|\le 2m-2d(u'')\le 2m-4.$
If $S\cap T=\varnothing$, let $u'=v_0v_1\cdots v_\ell=u''$ be a
shortest all-positive path. Then $\ell\ge3$ since there is no common
positive neighbor of $u'$ and $u''$. The vertex $v_2$ lies in $D$
since an edge $u'v_2$ would shorten the path. Also $v_2\notin U$
because $u'v_1v_2$ is a positive walk. As $v_2$ is an internal vertex
of the path, $d(v_2)\ge2$. Therefore
$\sum_{v\in D}d(v)\ge\sum_{v\in U}d(v)+d(v_2)\ge|U|+2$.
With the indicator in (8) equal to $1$, we obtain $\sum_v b_{u'v}=2m-2d(u'')-\sum_{v\in D}d(v)+|U|+1\le 2m-2d(u'')-1\le 2m-5.$
If $w=u''$, interchanging $u'$ and $u''$ gives $\sum_v b_{u''v}\le2m-4$.

By the two cases above, $\sum_v b_{wv}\le 2m-4$ for every vertex $w$.
Combining $\lambda\ge d-1$ with (6) and $\sum_w q_w^2=1$, we obtain
\[
\begin{aligned}
	d(d-1)
	&\le \lambda^2+\lambda
	\le \sum_{w,v} b_{wv}q_wq_v\\
	&\le \sum_w q_w^2\sum_v b_{wv}
	\le 2m-4=d(d-1).
\end{aligned}
\]
Equality holds throughout, so $\lambda^2+\lambda=d(d-1)$.
Since $x^2+x$ is strictly increasing for $x\ge0$, we have $\lambda=d-1$. In particular, the sum
$\sum_w q_w^2(2m-4-\sum_v b_{wv})=0$ and each summand is
nonnegative. Thus
\begin{equation}\tag{9}
	\sum_v b_{wv}=2m-4 \ \text{whenever }q_w>0.
\end{equation}
Since $m\ge4$ and the underlying graph is simple, we have $n\ge4$.
If $q_{u'}=q_{u''}=0$, the eigenvalue equations propagate zero
coordinates along positive edges. Indeed, at a vertex with zero
coordinate the contribution from $u'u''$ is zero and the coordinates
of all positive neighbors sum to zero, so each is zero.
Deleting $u'u''$ preserves connectivity because there is an all-positive
path between its endpoints. This would give $\mathbf q=\mathbf0$, which is impossible.
Thus at least one of $q_{u'}$ and $q_{u''}$ is positive.
Suppose that $\sum_v b_{u'v}=2m-4$. The strict bound in Case~2
when $S\cap T=\varnothing$ implies that $S\cap T\ne\varnothing$.
The bound $\sum_v b_{u'v}\le 2m-2d(u'')\le 2m-4$ then gives $d(u'')=2$.
Hence $T$ consists of one vertex in $S$, so $U=\varnothing$.
By (8), $\sum_{v\in D}d(v)=0$. Since there are no isolated vertices,
$D=\varnothing$. Thus $u'$ is adjacent to every other vertex and
$d(u')=n-1$. Interchanging $u'$ and $u''$ shows that
$\sum_v b_{u''v}=2m-4$ implies $d(u')=2$ and $d(u'')=n-1$.
If $q_{u''}>0$, then (9) gives $\sum_v b_{u''v}=2m-4$.
By the preceding argument, $d(u')=2$ and $d(u'')=n-1$, contrary
to $d(u')\ge d(u'')$. Therefore $q_{u''}=0$ and $q_{u'}>0$.
Applying (9) with $w=u'$ gives $\sum_v b_{u'v}=2m-4$, so $u'$ is
adjacent to every other vertex and $d(u'')=2$.
This excludes the first subcase of Case~1 in the equality analysis,
since every $w\notin\{u',u''\}$ is adjacent to $u'$.
Let $u$ be the unique positive neighbor of $u''$.
The eigenvalue equation at $u''$ gives
$0=\lambda q_{u''}=q_u-q_{u'}$, so $q_u=q_{u'}$.
For each $v\notin\{u',u'',u\}$, every walk of length one or two from $u'$ to
$v$ is positive, and the edge $u'v$ is such a walk. Thus $b_{u'v}>0$,
and equality in (6) gives $q_v=q_{u'}$. Consequently,
$q_v=q_{u'}>0$ for all $v\ne u''$.
The $n-2$ positive neighbors of $u'$ each contribute $q_{u'}$ to its
eigenvalue equation, while $q_{u''}=0$. Thus
$\lambda q_{u'}=(n-2)q_{u'}$, giving $\lambda=n-2$.
For every $v\ne u''$, all neighbors of $v$ in $\widetilde\Gamma-u''$
are joined to $v$ by positive edges. Since $q_{u''}=0$,
the equation at $v$ gives
$\lambda q_{u'}=d_{\widetilde\Gamma-u''}(v)q_{u'}$.
Thus every vertex of $\widetilde\Gamma-u''$ has degree $n-2$ in that
graph, so $\widetilde{\Gamma}-u''\cong (K_{n-1},+)$. As $u''$ has one positive and one negative edge to that clique and
$n-2=\lambda=d-1$, we conclude that $\widetilde\Gamma$ is switching isomorphic to $\Gamma'_d$.\qed

Thus (i) holds. Henceforth assume $1\le r\le d-1$.

\begin{claim}\label{claim4}
  For each $v\in V(\widetilde{\Gamma})$, $q_v>0$. 
\end{claim}
\nopagebreak[4]
\noindent\emph{Proof.}
Since $1\le t-2$, Lemma~\ref{lemma10} gives $\Gamma_{d,r,1}\in\mathcal F_{m,t}$.
By extremality and Lemmas~\ref{lemma2} and~\ref{lemma9},
$\lambda\ge\lambda_1(\Gamma_{d,r,1})
>\rho(H_{d,r})=\rho_{m-2}.$
Suppose $q_{u''}=0$. Write $\widetilde\Gamma-u''=(H,+)$ and note that $|E(H)|=m-d(u'')\le m-2$. Write
$V(H)=\{v_1,\ldots,v_{n-1}\}$. Set
$\mathbf z=(q_{v_1},\ldots,q_{v_{n-1}})^T$. Then
$\mathbf z^T\mathbf z=1$ and
\[
\lambda=\mathbf q^TA(\widetilde\Gamma)\mathbf q
=\mathbf z^TA(H)\mathbf z
\le\rho(H)\le\rho_{m-2},
\]
a contradiction. Similarly, $q_{u'}>0$.
Suppose that \(q_v=0\) for some
\(v\notin\{u',u''\}\). Hence
$0=\lambda q_v=\sum_{w\in N(v)}q_w.$
Since \(\mathbf q\) is a nonnegative eigenvector, it follows that
$q_w=0$ for every $w\in N(v).$
By Claim~\ref{claim1}, take a shortest path $v=v_0\cdots v_\ell=u'$.
Let $v_j$ be the first vertex on this path belonging to $\{u',u''\}$.
Every edge incident with $v_i$ is positive for $0\le i<j$.
Starting from $q_{v_0}=0$, the eigenvalue equations and the
nonnegativity of $\mathbf q$ give $q_{v_0}=\cdots=q_{v_j}=0$.
This contradicts $q_{v_j}>0$ since $v_j\in\{u',u''\}$.
Therefore, every coordinate of $\mathbf q$ is positive.\qed

\begin{claim}\label{claim5}
	If $uv\in E^+(\widetilde\Gamma)$, then $q_uq_v>q_{u'}q_{u''}$.
\end{claim}
\nopagebreak[4]
\noindent\emph{Proof.}
Suppose a positive edge $uv$ satisfies $q_uq_v\le q_{u'}q_{u''}$.
We construct a new graph $H$ from $G$ by deleting $u'u''$ and $uv$.
Clearly, $|E(H)|=m-2$.
By the Rayleigh principle and the inequality
$\lambda>\rho_{m-2}$ established in the proof of Claim~\ref{claim4},
we have
\[
\lambda>\rho_{m-2}\ge\rho(H)\ge
\mathbf q^TA(H)\mathbf q
=\lambda+2q_{u'}q_{u''}-2q_uq_v\ge\lambda,
\]
a contradiction.
Therefore $q_uq_v>q_{u'}q_{u''}$ for $uv\in E^+(\widetilde\Gamma)$.
In particular, $q_v>q_{u''}$ for every $v\in S$,
$q_v>q_{u'}$ for every $v\in T$,
and $q_z>\max\{q_{u'},q_{u''}\}$ for every $z\in Z$.\qed

\begin{claim}\label{claim6}
	$Z\ne\varnothing$ and $F[Z]\cong(K_{|Z|},+)$.
\end{claim}
\nopagebreak[4]
\noindent\emph{Proof.}
We first prove that \(Z\ne\varnothing\). Suppose, to the contrary,
that \(Z=\varnothing\). Assume first that \(d(u'')=2\).
Write \(T=\{v\}\) and choose \(u\in S\). Since \(Z=\varnothing\),
we have \(u''u,u'v\notin E(\widetilde\Gamma)\).
If \(q_u\ge q_v\), then we construct a new signed graph \(\Gamma'\)
from \(\widetilde\Gamma\) by deleting the positive edge \(u''v\)
and adding the positive edge \(u''u\).
Clearly, \(|E(\Gamma')|=|E(\widetilde\Gamma)|=m\), and the triangle
induced by \(\{u',u'',u\}\) is negative in \(\Gamma'\).
Moreover, every unbalanced signed subgraph of \(\Gamma'\) must
contain \(u'u''\). Since \(d_{\Gamma'}(u'')=2<t\), no such signed
subgraph can have underlying graph \(K_{t,t}\).
Thus \(\Gamma'\in\mathcal F_{m,t}\).
Since $\mathbf q$ is positive by Claim~\ref{claim4},
Lemma~\ref{lemma5}(iv) gives $\lambda_1(\Gamma')>\lambda$,
contrary to the extremality of $\widetilde\Gamma$.
If \(q_u<q_v\), then we construct a new signed graph \(\Gamma''\)
from \(\widetilde\Gamma\) by deleting the positive edge \(u'u\)
and adding the positive edge \(u'v\).
Clearly, \(|E(\Gamma'')|=|E(\widetilde\Gamma)|=m\), and the triangle
induced by \(\{u',u'',v\}\) is negative in \(\Gamma''\).
Moreover, every unbalanced signed subgraph of \(\Gamma''\) must
contain \(u'u''\). Since \(d_{\Gamma''}(u'')=2<t\), no such signed
subgraph can have underlying graph \(K_{t,t}\).
Thus \(\Gamma''\in\mathcal F_{m,t}\).
By Lemma~\ref{lemma5}(iv), $\lambda_1(\Gamma'')>\lambda$,
contrary to the extremality of $\widetilde\Gamma$.
So \(d(u')\ge d(u'')\ge3\).
Suppose first that $q_{u'}\ge q_{u''}$. Choose an all-positive path from
$u'$ to $u''$ and let $v_0u''$ be its last edge. We construct a new signed graph
$\Gamma'$ from $\widetilde\Gamma$ by deleting the positive edges $u''v$
and adding the positive edges $u'v$ for all
$v\in N^+(u'')\setminus\{v_0\}$. Since $Z=\varnothing$, none of the added
edges is already present. Clearly, \(|E(\Gamma')|=|E(\widetilde\Gamma)|=m\),
and the chosen path together with
$u'u''$ forms a negative cycle in $\Gamma'$, so $\Gamma'$ is unbalanced.
Every unbalanced signed subgraph of $\Gamma'$ contains $u'u''$.
Since $d_{\Gamma'}(u'')=2<t$, no such signed subgraph can have
underlying graph $K_{t,t}$. Hence $\Gamma'\in\mathcal F_{m,t}$. Since $d(u'')\ge3$, at least one
edge is moved. By the Rayleigh principle and Claim~\ref{claim4},
\[
\lambda_1(\Gamma')\ge\mathbf q^TA(\Gamma')\mathbf q
=\lambda+2(q_{u'}-q_{u''})\sum_{v\in N^+(u'')\setminus\{v_0\}}q_v
\ge\lambda.
\]
By the extremality of $\widetilde\Gamma$, equality holds throughout,
and hence $A(\Gamma')\mathbf q=\lambda\mathbf q$. However,
$0=\bigl((A(\Gamma')-A(\widetilde\Gamma))\mathbf q\bigr)_{u'}
=\sum_{v\in N^+(u'')\setminus\{v_0\}}q_v>0$, a contradiction.
If $q_{u'}<q_{u''}$, then the same argument applies with the roles of $u'$
and $u''$ reversed, since $d(u')\ge d(u'')\ge3$. Therefore,
$Z\ne\varnothing$.

Next we prove that $F[Z]\cong(K_{|Z|},+)$.
Suppose that $F[Z]\not\cong(K_{|Z|},+)$. Choose two distinct nonadjacent
vertices $u,v\in Z$ and label them so that $q_u\le q_v$.
We construct a new graph $H$ from $G$ by deleting
\(u'u''\), \(u'u\) and \(u''u\), and adding the edge \(uv\).
Clearly, $|E(H)|=m-2$.
Since $u\in Z=S\cap T$,
Claim~\ref{claim5} gives $q_u>\max\{q_{u'},q_{u''}\}$.
By the Rayleigh principle and the inequality
$\lambda>\rho_{m-2}$ established in the proof of Claim~\ref{claim4},
we have
\[
\begin{aligned}
	\lambda>\rho_{m-2}\ge\rho(H)
	&\ge\mathbf q^TA(H)\mathbf q\\
	&=\lambda+2(q_{u'}q_{u''}-q_uq_{u'}-q_uq_{u''}+q_uq_v)\\
	&=\lambda+2\bigl((q_u-q_{u'})(q_u-q_{u''})+q_u(q_v-q_u)\bigr)\\
	&>\lambda,
\end{aligned}
\]
a contradiction. Thus $F[Z]\cong(K_{|Z|},+)$.\qed

\begin{fact}\label{fact1}
$\widetilde\Gamma$ is $\mathcal K_{t,t}^{-}$-free if and only if $|T|\le t-2$ or $|S\cup T|\le 2t-3$.

\end{fact}
\nopagebreak[4]
\noindent\emph{Proof.}
For necessity in $\widetilde\Gamma$, suppose to the contrary that $|T|\ge t-1$ and
$|S\cup T|\ge 2t-2$. Since $d(u')\ge d(u'')$, we have
$|S|\ge |T|\ge t-1$. We first show that $uv\in E(F)$ for every pair of distinct vertices
$u\in S$ and $v\in T$. Suppose that $u\in S\setminus T$, $v\in T$,
and $uv\notin E(F)$. We construct a new signed graph $\Gamma'$ from $\widetilde\Gamma$
by deleting the positive edge $u'u$ and adding the positive edge $uv$. Clearly, \(|E(\Gamma')|=|E(\widetilde\Gamma)|=m\),
and for every $z\in Z$, the triangle induced by $\{u',u'',z\}$
remains negative in $\Gamma'$. Any new forbidden signed subgraph
would have to contain both $uv$ and $u'u''$. However, $u$ is adjacent
to neither $u'$ nor $u''$ in $\Gamma'$, so it cannot lie in a signed
subgraph with underlying graph $K_{t,t}$ containing $u'u''$.
Hence $\Gamma'\in\mathcal F_{m,t}$. By Claims~\ref{claim4} and~\ref{claim5},
$\mathbf q$ is positive and $q_v>q_{u'}$. Lemma~\ref{lemma5}(iv) gives
$\lambda_1(\Gamma')>\lambda$, contrary to the extremality of $\widetilde\Gamma$.
Exchanging $u'$ and $u''$ gives the same contradiction when
$u\in S$, $v\in T\setminus S$, and $uv\notin E(F)$.
The remaining pairs have both vertices in $Z$, and they are adjacent
by Claim~\ref{claim6}. Since $|S\cup T|\ge2t-2$, we choose $U\subseteq S$ with $|U|=t-1$, taking as many vertices from
$S\setminus T$ as possible. Then
$|T\setminus U|
=\min\{|T|,|S\cup T|-(t-1)\}\ge t-1.$
Choose $W\subseteq T\setminus U$ with $|W|=t-1$.
Every edge between $U$ and $W$ is present and positive.
Together with $u'u''$ and the positive edges from $u'$ to $U$ and
from $u''$ to $W$, these edges form a signed subgraph with underlying
graph $K_{t,t}$ with parts $\{u'\}\cup W$ and $\{u''\}\cup U$.
The signed subgraph contains a negative $4$-cycle through $u'u''$
and hence belongs to $\mathcal K_{t,t}^{-}$. This contradiction
completes the proof of necessity.
For sufficiency, we prove a slightly more general statement.
Consider any signed graph with a unique negative edge $u'u''$.
Let $S$ and $T$ be the positive neighborhoods of $u'$ and $u''$,
respectively. Suppose that $|T|\le t-2$ or $|S\cup T|\le2t-3$.
Any unbalanced signed subgraph with underlying graph $K_{t,t}$
must contain $u'u''$. Its two parts can be written as $\{u'\}\cup W$
and $\{u''\}\cup U$, with $U\subseteq S$, $W\subseteq T$,
$U\cap W=\varnothing$, and $|U|=|W|=t-1$.
This forces $|T|\ge t-1$ and $|S\cup T|\ge 2t-2$,
contradicting the assumed size condition.\qed

\begin{claim}\label{claim7}
 $T\subseteq S$.
\end{claim}
\nopagebreak[4]
\noindent\emph{Proof.}
Suppose that $T\setminus S\neq\varnothing$. Since $|S|\geq |T|$, we also have $S\setminus T\neq\varnothing$. Choose $u\in S\setminus T$ and $v\in T\setminus S$. Suppose first that $q_u\geq q_v$. We construct a new signed graph $\Gamma'$ from $\widetilde{\Gamma}$ by deleting the positive edge $u''v$ and adding the positive edge $u''u$. Clearly, $|E(\Gamma')|=|E(\widetilde{\Gamma})|=m$, and the triangle induced by $\{u',u'',u\}$ is negative in $\Gamma'$. Let $S'$ and $T'$ be the positive neighborhoods of $u'$ and $u''$ in $\Gamma'$, respectively. Then $S'=S$, $T'=(T\setminus\{v\})\cup\{u\}$. Since $|T'|=|T|$ and $S'\cup T'=(S\cup T)\setminus\{v\}$, we still have
$|T'|\le t-2 \ \text{or}\ |S'\cup T'|\le 2t-3.$
By the sufficiency part of Fact~\ref{fact1}, $\Gamma'\in\mathcal F_{m,t}$. Since $\mathbf q$ is
positive by Claim~\ref{claim4}, Lemma~\ref{lemma5}(iv) gives
$\lambda_1(\Gamma')>\lambda$, contrary to the extremality of $\widetilde\Gamma$.
If \(q_u<q_v\), we instead delete the positive edge \(u'u\) and add
the positive edge \(u'v\). By the same argument, the sufficiency part of Fact~\ref{fact1} gives
$\Gamma'\in\mathcal F_{m,t}$, and Lemma~\ref{lemma5}(iv) gives
$\lambda_1(\Gamma')>\lambda$, again contradicting the extremality of
$\widetilde\Gamma$.
Therefore, \(T\subseteq S\).\qed 

For the remainder of the structural argument, write
$a=|S|$ and $b=|T|$. By Claim~\ref{claim7}, \(S\cup T=S\). Thus the size condition in
Fact~\ref{fact1} reduces to
$|T|\leq t-2
\ \text{or}\
|S|\leq2t-3.$ Since $d(u'')\geq2$, we have $1\leq |T|\leq |S|$, i.e., \(1\le b\le a\). Moreover,
$	(\lambda-1)(q_{u'}-q_{u''})
=\sum_{v\in S\setminus T}q_v\ge0,$
so \(q_{u'}\ge q_{u''}\).
For $\eta\ge1$ and integers $1\le b\le a\le k_i\le c-1$
$(1\le i\le \eta)$, the signed graph $\Lambda_{c,a,b}^{\eta}$ is obtained from
$\Gamma_{c,a,b}$ by adding new mutually nonadjacent vertices
$w_1,\ldots,w_\eta$ and the positive edges $w_iv_j$ for
$1\le j\le k_i$. Thus
$N_{\Lambda_{c,a,b}^{\eta}}(w_i)=\{v_1,\ldots,v_{k_i}\}\ (1\le i\le \eta)$ and $|E(\Lambda_{c,a,b}^{\eta})|=\binom c2+a+b+1+\sum_{i=1}^\eta k_i.$

\begin{claim}\label{claim8}
	If $F\not\cong(K_{n-2},+)$, then there exist positive integers
	$\eta,a,b,c$ such that $\widetilde\Gamma$ is switching
	isomorphic to a signed graph $\Lambda_{c,a,b}^{\eta}$
	constructed above.
\end{claim}
\nopagebreak[4]
\noindent\emph{Proof.}
For each signed graph $\Gamma'$ constructed below, write
$S'=N^+_{\Gamma'}(u')$ and $T'=N^+_{\Gamma'}(u'')$.
We first assert that $q_u>q_w$ for every $u\in S$ and
$w\in V(F)\setminus S$, and that $q_v>q_u$ for every
$v\in T$ and $u\in S\setminus T$.
Suppose first that $u\in S$, $w\in V(F)\setminus S$
and $q_u\le q_w$.
We construct a new signed graph \(\Gamma'\) from $\widetilde\Gamma$
by deleting the positive edge $u'u$ and adding the positive edge $u'w$.
If $u\in T$, we also delete the positive edge $u''u$ and add
the positive edge $u''w$.
Clearly, $|E(\Gamma')|=m$.
Note that $S'=(S\setminus\{u\})\cup\{w\}$ and $T'=T$ when $u\in S\setminus T$, while $T'=(T\setminus\{u\})\cup\{w\}$ when $u\in T$.
In either case, $T'\subseteq S'$, and the triangle induced by
$\{u',u'',z\}$ is negative in $\Gamma'$ for every $z\in T'$.
Thus $|T'|=b$ and $|S'\cup T'|=a$, and so $|T'|\le t-2$ or
$|S'\cup T'|\le2t-3$ by Fact~\ref{fact1} and Claim~\ref{claim7}.
By the sufficiency part of Fact~\ref{fact1}, $\Gamma'\in\mathcal F_{m,t}$.
Since $q_w\ge q_u$, the same Rayleigh quotient argument as in
the proof of Claim~\ref{claim6} gives $\lambda_1(\Gamma')\ge\lambda$.
Equality would imply $A(\Gamma')\mathbf q=\lambda\mathbf q$.
However, $\bigl((A(\Gamma')-A(\widetilde\Gamma))\mathbf q\bigr)_w$
is $q_{u'}$ if $u\notin T$ and $q_{u'}+q_{u''}$ if $u\in T$.
Both are positive by Claim~\ref{claim4}, so $\lambda_1(\Gamma')>\lambda$,
a contradiction.
Next, suppose that $v\in T$, $u\in S\setminus T$ and $q_v\le q_u$.
We construct a new signed graph \(\Gamma'\) from $\widetilde\Gamma$
by deleting the positive edge $u''v$ and adding the positive edge $u''u$.
Clearly, $|E(\Gamma')|=m$, and the triangle induced by
$\{u',u'',u\}$ is negative in $\Gamma'$.
We have $S'=S$ and $T'=(T\setminus\{v\})\cup\{u\}\subseteq S'$.
Thus $|T'|=b$ and $|S'\cup T'|=a$.
As above, the sufficiency part of Fact~\ref{fact1} gives $\Gamma'\in\mathcal F_{m,t}$,
and Lemma~\ref{lemma5}(iv) gives
$\lambda_1(\Gamma')>\lambda$, a contradiction.
This proves the assertion.

Order the vertices of $F$ as $v_1,\ldots,v_{|V(F)|}$ so that
$q_{v_1}\ge\cdots\ge q_{v_{|V(F)|}}$.
By the preceding assertion, $T=\{v_1,\ldots,v_b\}$ and
$S=\{v_1,\ldots,v_a\}$.
We assert that for any three distinct vertices $v_i,v_j,v_k\in V(F)$
with $i<j$, if $v_jv_k\in E(F)$, then $v_iv_k\in E(F)$.
Otherwise, suppose that $v_jv_k\in E(F)$ but $v_iv_k\notin E(F)$.
We construct a new signed graph $\Gamma'$ from $\widetilde\Gamma$ by
deleting the positive edge $v_jv_k$ and adding the positive edge $v_iv_k$.
Clearly, $|E(\Gamma')|=|E(\widetilde\Gamma)|=m$, and
the triangle induced by $\{u',u'',z\}$ remains negative in $\Gamma'$ for every $z\in T$.
We have $S'=S$ and $T'=T$. By the sufficiency part of Fact~\ref{fact1}, $\Gamma'\in\mathcal F_{m,t}$.
Since $q_{v_i}\ge q_{v_j}$, Lemma~\ref{lemma5}(iv) gives
$\lambda_1(\Gamma')>\lambda$, a contradiction.
Let $c$ be the order of a maximum clique in $F$.
We assert that $\{v_1,\ldots,v_c\}$ induces $(K_c,+)$ in $F$.
Otherwise, choose a maximum clique in $F$ containing as many vertices
of $\{v_1,\ldots,v_c\}$ as possible. Then there exist $i\le c<j$
such that $v_i$ is outside this clique and $v_j$ belongs to it.
By the preceding adjacency property, $v_i$ is adjacent to every
vertex of the clique other than $v_j$. Replacing $v_j$ by $v_i$ gives a maximum
clique containing more vertices of $\{v_1,\ldots,v_c\}$,
a contradiction.
Let $W=V(F)\setminus\{v_1,\ldots,v_c\}=\{w_1,\ldots,w_\eta\}$,
where $w_i=v_{c+i}$ for $1\le i\le \eta$ and $\eta=|V(F)|-c\ge1$.
We assert that $W$ must be independent.
Otherwise, suppose that $w_iw_j\in E(F)$ for some $1\le i<j\le\eta$.
Then $v_pw_j\in E(F)$ for every $1\le p\le c$.
Thus $\{v_1,\ldots,v_c,w_j\}$ induces $(K_{c+1},+)$ in $F$,
contrary to the maximality of $c$.
Moreover, by the preceding adjacency property and the maximality of $c$,
we have $N_F(w_i)=\{v_1,\ldots,v_{k_i}\}$ and
$0\le k_i\le c-1$ for every $1\le i\le \eta$.

Finally, we assert that $k_i\ge a$ for every $1\le i\le\eta$.
Otherwise, there exists  $i\in\{1,\ldots,\eta\}$ such that $k_i<a$, and set $w=w_i$.
We first show that $q_w>q_{u'}$.
If $w\in T$, then $q_w>q_{u'}$ by Claim~\ref{claim5}.
Suppose that $w\notin T$ and $q_w\le q_{u'}$.
We construct a new signed graph $\Gamma'$ from $\widetilde\Gamma$ by
deleting $u'u''$ and adding the negative edge $u''w$. Clearly,
$|E(\Gamma')|=|E(\widetilde\Gamma)|=m$. The unique negative edge
of $\Gamma'$ is $u''w$, and $N_{\Gamma'}^+(u'')=T$.
If $w\in S\setminus T$, then
$N_{\Gamma'}^+(w)=N_F(w)\cup\{u'\}$ and
$|T\cup N_{\Gamma'}^+(w)|=\max\{b,k_i\}+1\le a$,
since $b<a$ and $k_i<a$. For any $z\in T$, the cycle $wu'zu''w$
is a negative cycle of $\Gamma'$. If $w\notin S$, then $k_i\ge1$
by the connectedness of $\widetilde\Gamma$. In this case,
$N_{\Gamma'}^+(w)=N_F(w)$,
$|T\cup N_{\Gamma'}^+(w)|=\max\{b,k_i\}\le a$, and
$v_1\in T\cap N_F(w)$, so the triangle induced by
$\{u'',w,v_1\}$ is negative in $\Gamma'$. Thus $\Gamma'$ is unbalanced in both cases.
Since $|T|=b$, $|T\cup N_{\Gamma'}^+(w)|\le a$, and either
$b\le t-2$ or $a\le2t-3$, the sufficiency argument in the proof of
Fact~\ref{fact1}, applied to $u''w$, gives $\Gamma'\in\mathcal F_{m,t}$.
By $q_w\le q_{u'}$ and the Rayleigh principle, we have
\[
\lambda_1(\Gamma')\ge\mathbf q^TA(\Gamma')\mathbf q
=\lambda+2q_{u''}(q_{u'}-q_w)\ge\lambda.
\]
The extremality of $\widetilde\Gamma$ forces $A(\Gamma')\mathbf q=\lambda\mathbf q$. However,
$0=\bigl((A(\Gamma')-A(\widetilde\Gamma))\mathbf q\bigr)_{u'}
=q_{u''}>0$ by Claim~\ref{claim4}, a contradiction.
Thus $q_w>q_{u'}$.

Set $v=v_{k_i+1}$ in $\widetilde\Gamma$. Then
$v\in S\setminus N_F(w)$ and $v\ne w$. We construct a new signed graph
$\Gamma''$ from $\widetilde\Gamma$ by deleting the positive edge $u'v$
and adding the positive edge $wv$. Clearly,
$|E(\Gamma'')|=|E(\widetilde\Gamma)|=m$, $N_{\Gamma''}^+(u')=S\setminus\{v\}$ and $N_{\Gamma''}^+(u'')=T$.
Since $|T|=b$ and
$|(S\setminus\{v\})\cup T|\le a$, the sufficiency argument in the proof of Fact~\ref{fact1} rules out a
forbidden signed subgraph in $\Gamma''$.
If $b=1$ and $k_i=0$, then $w\notin T=\{v_1\}$, and connectedness
forces $w\in S\setminus T$. In this case, $\lambda q_w=q_{u'}$,
contrary to $q_w>q_{u'}$ and $\lambda>1$.
Thus $b\ge2$ or $k_i\ge1$, so $T\setminus\{v\}\ne\varnothing$.
For any $z\in T\setminus\{v\}$, the triangle induced by
$\{u',u'',z\}$ remains negative in $\Gamma''$.
Therefore $\Gamma''\in\mathcal F_{m,t}$.
Since $q_w>q_{u'}$, Lemma~\ref{lemma5}(iv) gives
$\lambda_1(\Gamma'')>\lambda$, contrary to the extremality of
$\widetilde\Gamma$.
Hence $a\le k_i\le c-1$ for every $1\le i\le\eta$.
Since $\eta\ge1$, this gives $T\subseteq S\subseteq\{v_1,\ldots,v_c\}$.
With this labeling, $\widetilde\Gamma$ is switching isomorphic to
a signed graph $\Lambda_{c,a,b}^{\eta}$ constructed above,
where $k_i=d_F(w_i)$ for $1\le i\le\eta$.
Thus $\eta,a,b,c$ are the desired positive integers.
\qed

\begin{claim}\label{claim9}
Let $c\ge3$ and $1\le a\le k_1\le c-1$. Then
$
\lambda_1(\Lambda_{c,a,1}^{1})<
\begin{cases}
\lambda_1(\Gamma_{c,a+k_1,1}),&a+k_1\le c,\\
\lambda_1(\Gamma_{c+1,a+k_1-c,1}),&a+k_1>c.
\end{cases}
$
\end{claim}
\nopagebreak[4]
\noindent\emph{Proof.}
Define
\begin{equation}\tag{10}
\begin{aligned}
P_a(\lambda)&=\lambda^4+2\lambda^3-\lambda^2-\lambda-a(\lambda^2+\lambda-1),\\
Q_a(\lambda)&=a^2(\lambda^2+\lambda-1)-a(2\lambda+1)+\lambda^2+\lambda.
\end{aligned}
\end{equation}
Then $f_{c,a,1}(\lambda)=(\lambda-c+1)P_a(\lambda)-Q_a(\lambda)$. Order the vertices of $\Lambda_{c,a,1}^{1}$ as
$v_1,\ldots,v_c,u',w_1,u''$.
Since $N^+_{\Lambda_{c,a,1}^{1}}(w_1)=\{v_1,\ldots,v_{k_1}\}$, we have 
\[
\lambda I-A(\Lambda_{c,a,1}^{1})=
\begin{pmatrix}
(\lambda+1)I_c-J_c&-\mathbf v_a&-\mathbf v_{k_1}&-\mathbf v_1\\
-\mathbf v_a^T&\lambda&0&1\\
-\mathbf v_{k_1}^T&0&\lambda&0\\
-\mathbf v_1^T&1&0&\lambda
\end{pmatrix}
=\begin{pmatrix}
	(\lambda+1)I_c-J_c&-V\\-V^T&B
\end{pmatrix},
\]
where $V=(\mathbf v_a\ \mathbf v_{k_1}\ \mathbf v_1)$ and $B=\begin{pmatrix}
	\lambda&0&1\\
	0&\lambda&0\\
	1&0&\lambda
\end{pmatrix}$.
For $\lambda>c-1$, the matrix $(\lambda+1)I_c-J_c$ is positive
definite. Eliminating it gives the Schur complement

\[
\begin{aligned}
	S(\lambda)
	&=B-V^T
	\bigl((\lambda+1)I_c-J_c\bigr)^{-1}
	V\\
	&=B-V^T
	\left(
	\frac{1}{\lambda+1}I_c
	+
	\frac{1}{(\lambda+1)(\lambda-c+1)}J_c
	\right)
	V\\
	&=B-
	\frac{1}{\lambda+1}
	\begin{pmatrix}
		a&a&1\\
		a&k_1&1\\
		1&1&1
	\end{pmatrix}
	-
	\frac{1}{(\lambda+1)(\lambda-c+1)}
	\begin{pmatrix}
		a\\
		k_1\\
		1
	\end{pmatrix}
	(a\ k_1\ 1)\\
	&=R(\lambda)
	-\frac1{(\lambda+1)(\lambda-c+1)}
	\begin{pmatrix}a\\k_1\\1\end{pmatrix}(a\ k_1\ 1),
\end{aligned}
\]
where
\[
R(\lambda)=\begin{pmatrix}
	\lambda-\dfrac a{\lambda+1}&-\dfrac a{\lambda+1}&1-\dfrac1{\lambda+1}\\
	-\dfrac a{\lambda+1}&\lambda-\dfrac{k_1}{\lambda+1}&-\dfrac1{\lambda+1}\\
	1-\dfrac1{\lambda+1}&-\dfrac1{\lambda+1}&\lambda-\dfrac1{\lambda+1}
\end{pmatrix}.
\]
For \(c\ge3\), \(a\le k_1\le c-1\) and \(\lambda>c-1\),
the diagonal dominance margins of \(R(\lambda)\) are
$\frac{\lambda^2-2a}{\lambda+1}$,
$\frac{\lambda(\lambda+1)-a-k_1-1}{\lambda+1}$ and
$\frac{\lambda^2-2}{\lambda+1}$, all of which are positive.
Thus \(R(\lambda)\) is positive definite. Let
$
z_1=(k_1,-a,0)^T$ and $
z_2=(1,0,-a)^T
$. Set
$
\mathcal U:=\operatorname{span}\{z_1,z_2\}
=
\begin{pmatrix}a\\k_1\\1\end{pmatrix}^{\perp}.
$
For every nonzero \(z\in\mathcal U\),
\[	z^TS(\lambda)z
=
z^T\left(
R(\lambda)
-
\frac{1}{(\lambda+1)(\lambda-c+1)}
\begin{pmatrix}a\\k_1\\1\end{pmatrix}
(a\ k_1\ 1)
\right)z=z^TR(\lambda)z>0.\]
By Lemma~\ref{lemma6},
\[
\lambda_2(S(\lambda))
\ge
\min_{\substack{z\in\mathcal U\\z\ne0}}
\frac{z^TS(\lambda)z}{z^Tz}
=
\min_{\substack{z\in\mathcal U\\z\ne0}}
\frac{z^TR(\lambda)z}{z^Tz}
>0.
\]
Therefore, \(S(\lambda)\) has at least two positive eigenvalues.
A direct calculation yields
\[
\det S(\lambda)
=
\frac{g_{c,a,k_1}(\lambda)}
{(\lambda+1)^3(\lambda-c+1)},
\]
where 
\[
	g_{c,a,k_1}(\lambda)=\lambda(\lambda+1)f_{c,a,1}(\lambda)
	-(\lambda-c+1+k_1)\bigl(k_1P_a(\lambda)+Q_a(\lambda)\bigr).
\tag*{(11)}\]
Therefore,
\[
\begin{aligned}
	\det\bigl(\lambda I-A(\Lambda_{c,a,1}^{1})\bigr)
	&=
	\det\bigl((\lambda+1)I_c-J_c\bigr)\det S(\lambda)\\
	&=
	(\lambda-c+1)(\lambda+1)^{c-1}
	\frac{g_{c,a,k_1}(\lambda)}
	{(\lambda+1)^3(\lambda-c+1)}\\
	&=
	(\lambda+1)^{c-4}g_{c,a,k_1}(\lambda)
	\ (\text{since $\lambda>c-1$}).
\end{aligned}
\]
Moreover, \(\det S(\lambda)\) and \(g_{c,a,k_1}(\lambda)\) have the same sign.
As \(S(\lambda)\) has at least two positive eigenvalues, the sign
of its third eigenvalue is determined by \(\det S(\lambda)\).
Since the matrix
$
(\lambda+1)I_c-J_c
$
is positive definite, the Schur-complement criterion in Lemma~\ref{lemma4}
shows that $g_{c,a,k_1}(\lambda)>0$ if and only if
$\lambda I-A(\Lambda_{c,a,1}^{1})$ is positive definite, or equivalently,
$\lambda_1(\Lambda_{c,a,1}^{1})<\lambda$.

Keep $a+k_1$ fixed and regard $a$ as a real variable. Direct differentiation gives
\[
\begin{aligned}
	\frac12\frac{d^2}{da^2}g_{c,a,k_1}(\lambda)
	&=(3a-3k_1+2c)(\lambda^2+\lambda-1)
	-2\lambda^4-6\lambda^3-3\lambda^2+1\\
	&\le2c(\lambda^2+\lambda-1)-2\lambda^4-6\lambda^3-3\lambda^2+1\ \text{(since $a\le k_1$)}\\
	&<-2\lambda^4-4\lambda^3+\lambda^2-1\ \text{(since $c<\lambda+1$)}\\
	&<0.
\end{aligned}
\]
Thus, for $\lambda>c-1$, the function $g_{c,a,k_1}(\lambda)$ is
strictly concave in $a$. Next we show positivity at the two
endpoints of the relevant interval.

\medskip\noindent\textbf{Case 1.} $a+k_1\le c$.

Here $1\le a\le(a+k_1)/2$. Set $\mu=\lambda_1(\Gamma_{c,a+k_1,1})$.
If $a+k_1<c$, then $c-1<\mu<c$ by Lemma~\ref{lemma9}.
If $a+k_1=c$, then $\Gamma_{c,c,1}\cong\Gamma'_{c+1}$, so $\mu=c$
by Lemma~\ref{lemma8}. Thus $c-1<\mu\le c$.
 By Lemma~\ref{lemma11}(i), $f_{c,a+k_1,1}(\mu)=0$. When $a=1$,
\[
\begin{aligned}
g_{c,1,a+k_1-1}(\mu)&=(\mu+1)\Bigl[
(a+k_1-1)\bigl((a+k_1-2)(2\mu-1)
 +(\mu-1)(2\mu^2+2\mu-1)\bigr)\\
&+(\mu+1-c)\bigl((a+k_1-2)(2\mu-1)+1\bigr)\Bigr]>0.
\end{aligned}
\]
When $a=k_1$,
\[
\begin{aligned}
&g_{c,(a+k_1)/2,(a+k_1)/2}(\mu)-g_{c,1,a+k_1-1}(\mu)\\
&=\frac{(\mu+1)(a+k_1-2)}4\Bigl[
(a+k_1-2)(\mu-1)(2\mu^2+4\mu-5)+6c(\mu-1)-2\mu^2-4\mu+10\Bigr]\\
&\ge0\ \text{(since\ $c\ge\mu>c-1\ge2$)}.
\end{aligned}
\]
By concavity, $g_{c,a,k_1}(\mu)>0$ for $1\le a\le(a+k_1)/2$. It follows that $\lambda_1(\Lambda_{c,a,1}^{1})<\mu=\lambda_1(\Gamma_{c,a+k_1,1})$.

\noindent\textbf{Case 2.} \(a+k_1>c\).

Since \(1\le a\le k_1\le c-1\), we have
$
1\le a+k_1-c\le c-2
\ \text{and}\
a+k_1-c+1\le a\le \frac{a+k_1}{2}.
$
Set
$
\mu=\lambda_1(\Gamma_{c+1,a+k_1-c,1}).
$
Since \(1\le a+k_1-c\le c-2\), Lemma~\ref{lemma9} gives
$
c<\mu<c+1.
$
By Lemma~\ref{lemma11}(i), $f_{c+1,a+k_1-c,1}(\mu)=0$.
When \(k_1=c-1\), substituting
\(f_{c+1,a-1,1}(\mu)=0\) into (11) yields
\[
\begin{aligned}
	g_{c,a,c-1}(\mu)
	&=(\mu+1)
	\Bigl[
	2\mu^2(\mu-c)+7\mu^2-3c\mu+7\mu+c-2
	\Bigr]\\
	&+(c-a-1)
	\Bigl[
	2\mu^4+7\mu^3+6\mu^2-2
	-a(\mu^2+\mu-1)
	\Bigr]\\
	&=(\mu+1)
	\Bigl[
	2\mu^2(\mu-c)+4\mu^2
	+3\mu(\mu-c)+7\mu+c-2
	\Bigr]\\
	&+(c-a-1)
	\Bigl[
	2\mu^4+6\mu^3+5\mu^2+\mu-2
	+(\mu-a)(\mu^2+\mu-1)
	\Bigr]\\
	&>0\ \text{(since\ $\mu>c\ge3$\ and \ $c-a-1\ge0$)}.
\end{aligned}
\]
When \(a=k_1\), set $h=2c-a-k_1.$
Then \(h\ge2\) and a direct substitution gives
\[
\begin{aligned}
	4g_{c,(a+k_1)/2,(a+k_1)/2}(\mu)
	&=h(\mu+1)
	\Bigl[
	2h\mu^3+(6h+2-4c)\mu^2
	+(3h+8-6c)\mu+2c-3h+2
	\Bigr]\\
	&=h(\mu+1)
	\Bigl[
	4\mu^2(\mu-c)+8\mu^2
	+6\mu(\mu-c)+14\mu+2c-4\\
	&+(h-2)(2\mu^3+6\mu^2+3\mu-3)
	\Bigr]\\
	&>0\ \text{(since\ $\mu>c\ge3$\ and \ $h\ge2$)}. 
\end{aligned}
\]
By concavity, $g_{c,a,k_1}(\mu)>0$ for $a+k_1-c+1\le a\le(a+k_1)/2$.
It follows that
$
\lambda_1(\Lambda_{c,a,1}^{1})<\mu
=
\lambda_1(\Gamma_{c+1,a+k_1-c,1}).
$\qed

\begin{claim}\label{claim10}
	For every $\Lambda_{c,a,1}^{\eta}\in\mathcal F_{m,t}$ of the above form with
	$\eta\ge1$ and $c\ge2$, we have
	$\lambda_1(\Lambda_{c,a,1}^{\eta})<\lambda_1(\Gamma_{d,r,1})=\lambda^*$.
\end{claim}
\nopagebreak[4]
\noindent\emph{Proof.}
Set $R=a+\sum_{i=1}^\eta k_i$.
Then $m-2=\binom c2+R=\binom d2+r$, where $1\le r\le d-1$.
If $R=c$, then $m-2=\binom{c+1}{2}$, which forces $d=c+1$ and
$r=0$ by the uniqueness of the representation, a contradiction.
Hence $R\ne c$. More precisely, $R<c$ implies $d=c$ and $r=R$,
whereas $R>c$ implies $d\ge c+1$.
We distinguish the cases $c=2$ and $c\ge3$.

\medskip\noindent\textbf{Case 1.} $c=2$.

Then $a=k_i=1$ for every $1\le i\le\eta$, and
$\Lambda_{c,a,1}^{\eta}$ consists of the negative triangle induced by
$\{u',u'',v_1\}$ and $m-3$ positive pendant edges incident with $v_1$.
Here $m=\eta+4\ge5$. Since $m=5$ would imply $r=0$, we have $m\ge6$.
Let $\mu=\lambda_1(\Lambda_{c,a,1}^{\eta})$ and
$\mathbf p=(p_{v_1},p_{u'},p_{u''},p_{v_2},p_{w_1},\ldots,p_{w_\eta})^T$
be a nonzero eigenvector corresponding to $\mu$.
Then $\mu\ge\sqrt{m-3}>1$ and
\[
\left\{
\begin{aligned}
	\mu p_{v_1} &= \sum_{z\in \{v_2,w_1,\dots,w_\eta\}} p_z + p_{u'} + p_{u''}, \\
	\mu p_z &= p_{v_1}\quad (z\in\{v_2,w_1,\ldots,w_\eta\}), \\
	\mu p_{u'} &= p_{v_1}-p_{u''}, \\
	\mu p_{u''} &= p_{v_1}-p_{u'}.
\end{aligned}
\right.
\]
Moreover, $p_{v_1}\ne0$, since $p_{v_1}=0$ would force
$\mathbf p=\mathbf0$.
Thus $\mu=\frac{m-3}{\mu}+\frac2{\mu+1}$ and hence
$\mu^2=m-1-\frac2{\mu+1}<m-1$.
If $d\ge5$, then
$
m-1=\binom d2+r+1
\le\frac{d(d+1)}2
<(d-1)^2.$
So $\mu<d-1<\lambda^*$ by Lemma~\ref{lemma9}.
For $d\le4$, the conditions $m\ge6$ and $r\ge1$ leave only
$m\in\{6,7,9,10,11\}$.
If $m=6$, then $(d,r)=(3,1)$.
By Lemma~\ref{lemma11}(i) and (1),
$\det\bigl(xI-A(\Gamma_{3,1,1})\bigr)
=f_{3,1,1}(x)=x(x^2-1)(x^2-5).$
So $\lambda^*=\sqrt{5}>\mu$.
If $m\in\{9,10\}$, then $d=4$. By Lemma~\ref{lemma9},
$\lambda^*>d-1=3\ge\sqrt{m-1}>\mu$.
If $m\in\{7,11\}$, let $\mathbf{x}$ be the vector indexed by
$V(\Gamma_{d,r,1})$ with entry $1$ at each vertex of the induced signed
subgraph $(H_{d,r},+)$ and entry $0$ at $u''$, then
$\lambda^*\ge
\frac{\mathbf{x}^TA(\Gamma_{d,r,1})\mathbf{x}}
{\mathbf{x}^T\mathbf{x}}
=\frac{2(m-2)}{d+1}.$
When $m=7$, we have $d=3$, giving
$\lambda^*\ge 5/2>\sqrt{6}>\mu$. When $m=11$, we have $d=4$,
giving $\lambda^*\ge 18/5>\sqrt{10}>\mu$.
Thus the assertion holds for $c=2$.

\medskip\noindent\textbf{Case 2.} $c\ge3$.

Set $h=\lambda^*+1-d$. The edge count gives $d\ge c$, and
Lemma~\ref{lemma9} gives $0<h<1$ and $\lambda^*>d-1\ge c-1\ge2$.
Since $\lambda^*>\rho^*$, equation (4) gives
$\lambda^*(\lambda^*+1)>\rho^*(\rho^*+1)=r+\frac{r^2}{\rho^*+1-d}>r+\frac{r^2}{h}$.
Multiplying by $h>0$ yields $\lambda^*(\lambda^*+1)h>rh+r^2$.
In the vertex order $v_1,\ldots,v_c,u',u'',w_1,\ldots,w_\eta$, we have
\[
\lambda^*I-A(\Lambda_{c,a,1}^{\eta})=
\begin{pmatrix}
	P&-\mathbf v_a&-\mathbf v_1&-B_0\\
	-\mathbf v_a^T&\lambda^*&1&\mathbf0\\
	-\mathbf v_1^T&1&\lambda^*&\mathbf0\\
	-B_0^T&\mathbf0&\mathbf0&\lambda^*I_\eta
\end{pmatrix},
\]
where $P=(\lambda^*+1)I_c-J_c$ and
$B_0=(\mathbf v_{k_1}\ \cdots\ \mathbf v_{k_\eta})$.
The matrix
$D=\begin{pmatrix}
	\lambda^*&1&\mathbf0\\
	1&\lambda^*&\mathbf0\\
	\mathbf0&\mathbf0&\lambda^*I_\eta
\end{pmatrix}$
is positive definite and its Schur complement is
$	P-(\mathbf v_a\ \mathbf v_1\ B_0)D^{-1}
\begin{pmatrix}\mathbf v_a^T\\\mathbf v_1^T\\B_0^T\end{pmatrix}
=P-W,$ where
\[
W=\frac1{\lambda^*}\sum_i\mathbf v_{k_i}\mathbf v_{k_i}^T
+\frac{\lambda^*(\mathbf v_a\mathbf v_a^T+\mathbf v_1\mathbf v_1^T)
	-\mathbf v_a\mathbf v_1^T-\mathbf v_1\mathbf v_a^T}{(\lambda^*)^2-1}.
\]
Since $\lambda^*>d-1\ge c-1>1$,
$P$ is positive definite and $W$ is positive semidefinite. Consequently,
$Z=P^{-1/2}WP^{-1/2}$ is positive semidefinite and
$P^{-1/2}(P-W)P^{-1/2}=I_c-Z$.
Thus $\rho(Z)\le\operatorname{tr}Z=\operatorname{tr}(P^{-1}W)<1$
implies $\lambda_1(\Lambda_{c,a,1}^{\eta})<\lambda^*$ by Lemma~\ref{lemma4}.
Using
\[
P^{-1}=\frac1{\lambda^*+1}I_c+
\frac1{(\lambda^*+1)(\lambda^*+1-c)}J_c,
\]
we obtain
$\lambda^*(\lambda^*+1)(\lambda^*+1-c)\operatorname{tr}(P^{-1}W)=a^2+\sum_i k_i^2+(\lambda^*+1-c)R+f(a),$ where
\[f(a)=\frac{(\lambda^*+1-c)((\lambda^*)^2-2\lambda^*+a)+(\lambda^*-a)^2}{(\lambda^*)^2-1}.\]
For $1\le a\le c-1$,
\[
f'(a)=\frac{\lambda^*+1-c+2a-2\lambda^*}{(\lambda^*)^2-1}
\le\frac{c-1-\lambda^*}{(\lambda^*)^2-1}<0.
\]
Hence $f(a)\le f(1)=(\lambda^*+2-c)(\lambda^*-1)/(\lambda^*+1)$.
Set
\begin{equation}\tag{12}
	\begin{aligned}
		N&=\lambda^*(\lambda^*+1)(\lambda^*+1-c)-(\lambda^*+1-c)R
		-a^2-\sum_i k_i^2-f(1)\\
		&\le\lambda^*(\lambda^*+1)(\lambda^*+1-c)
		\bigl(1-\operatorname{tr}(P^{-1}W)\bigr).
	\end{aligned}
\end{equation}
It therefore suffices to show that $N>0$.

\medskip\noindent\textbf{Subcase 2.1.} $R<c$.

Here $(d,r)=(c,R)$ and $r\ge2$. Since $a+\sum_{i=1}^\eta k_i = r$ with $a,k_1,\dots,k_\eta\ge 1$, we have $a^2+\sum_i k_i^2\le(r-1)^2+1$.
Using $f(1)=(h+1)(\lambda^*-1)/(\lambda^*+1)<2$ and $\lambda^*(\lambda^*+1)h>rh+r^2$, we obtain
\[
\begin{aligned}
	N
	&=\lambda^*(\lambda^*+1)h
	-rh-a^2-\sum_i k_i^2-f(1)\\
	&>r^2-a^2-\sum_i k_i^2-f(1)>2r-4\ge0.
\end{aligned}
\]

\medskip\noindent\textbf{Subcase 2.2.} $R>c$.

Then $d\ge c+1$.
If $\eta=1$, then $c<R=a+k_1\le2c-2$ and
$(d,r)=(c+1,R-c)$. Claim~\ref{claim9} gives
$\lambda_1(\Lambda_{c,a,1}^{1})<\lambda_1(\Gamma_{c+1,R-c,1})=\lambda^*$.
Now suppose that $\eta\ge2$. The edge count gives
$R=(d-c)d-\binom{d-c+1}{2}+r.$
Since $h=\lambda^*+1-d$,
$(\lambda^*+1)(\lambda^*+1-c)-R
=(\lambda^*+1)h+(d-c)h+\binom{d-c+1}{2}-r$.
Using $\lambda^*(\lambda^*+1)h>rh+r^2$ in (12), we obtain
\begin{equation}\tag{13}
	\begin{aligned}
		N
		&=\lambda^*\bigl((\lambda^*+1)(\lambda^*+1-c)-R\bigr)
		+(c-1)R-a^2-\sum_i k_i^2-f(1)\\
		&>\lambda^*\left(\binom{d-c+1}{2}+(d-c)h\right)-r(d-r-1) +(c-1)R-a^2-\sum_i k_i^2-f(1).
	\end{aligned}
\end{equation}

\medskip\noindent\textbf{Subcase 2.2.1.} $d\ge c+2$.

Since $\lambda^*(\lambda^*+1)h>rh+r^2$, we have
$\lambda^*h-r
>\frac{r(h+r)-r(\lambda^*+1)}{\lambda^*+1}
=-\frac{r(d-r)}{\lambda^*+1}.$ Because
$r\le d-1<\lambda^*+1$, it follows that
$-\frac{r(d-r)}{\lambda^*+1}>-(d-r).$
The edge count gives
$
d-r-1=\binom{d-c+1}{2}+(d-c)
+\bigl((d-c+1)(c-1)-R\bigr).$
Substituting this identity into (13), using the preceding lower
bound on $\lambda^*h-r$ and the inequality $f(1)<\lambda^*+2-c$, we deduce that
\[
\begin{aligned}
	N
	&>\binom{d-c+1}{2}(\lambda^*-r)+(d-c)(\lambda^*h-r)
	-r\bigl((d-c+1)(c-1)-R\bigr)
	\\&+(c-1)R-a^2-\sum_i k_i^2-f(1)\\
	&>\frac{(d-c-2)(d-c+1)}{2}(d-r)
	+\left(\binom{d-c+1}{2}-1\right)h\\&+(c-1)R-a^2-\sum_i k_i^2-(r-1)\bigl((d-c+1)(c-1)-R\bigr).
\end{aligned}
\]
Since $r\le d-1$ and $h>0$, we have
$\frac{(d-c-2)(d-c+1)}{2}(d-r)\ge0$ and
$\left(\binom{d-c+1}{2}-1\right)h>0.$
Thus it remains to show that
$(c-1)R-a^2-\sum_i k_i^2
-(r-1)\bigl((d-c+1)(c-1)-R\bigr)\ge0.$
If $R\ge(d-c+1)(c-1)$, then $r\ge1$ gives
$-(r-1)\bigl((d-c+1)(c-1)-R\bigr)\ge0.$
Also, since $a,k_i\le c-1$ and $R=a+\sum_i k_i$,
$a^2+\sum_i k_i^2
\le(c-1)\left(a+\sum_i k_i\right)=(c-1)R.$
Thus $N>0$. Now suppose that $R<(d-c+1)(c-1)$. The edge count gives
$0<R-(d-c)(c-1)=r+\binom{d-c+1}{2}<c-1.$
Let $x_1\le\cdots\le x_p$ be the nondecreasing rearrangement of
$(a,k_1,\ldots,k_\eta)$, where $p=\eta+1$.
Since $(d-c)(c-1)<R<(d-c+1)(c-1)$ and $x_i\le c-1$
for every $1\le i\le p$, we have $p\ge d-c+1$.
Let
$(y_1,\ldots,y_p)=
(\underbrace{0,\ldots,0}_{p-(d-c+1)},
R-(d-c)(c-1),\underbrace{c-1,\ldots,c-1}_{d-c}).$
Note that $(x_1,\ldots,x_p)\prec(y_1,\ldots,y_p)$ since
$\sum_{i=1}^p x_i=\sum_{i=1}^p y_i=R$ and
$
\sum_{j=i}^p x_j
\le\min\{(p-i+1)(c-1),R\}
=\sum_{j=i}^p y_j
\ (1\le i\le p).$
Hence, by Lemma~\ref{lemma7} with $\alpha=2$, we have
\[
a^2+\sum_i k_i^2
=\sum_{i=1}^p x_i^2
\le\sum_{i=1}^p y_i^2
=(d-c)(c-1)^2+\bigl(R-(d-c)(c-1)\bigr)^2.
\]
Consequently,
\[
\begin{aligned}
	(c-1)R-a^2-\sum_i k_i^2
	&\ge(c-1)R-(d-c)(c-1)^2
	-\bigl(R-(d-c)(c-1)\bigr)^2\\
	&=\bigl((d-c+1)(c-1)-R\bigr)
	\bigl(R-(d-c)(c-1)\bigr)\\
	&>(r-1)\bigl((d-c+1)(c-1)-R\bigr),
\end{aligned}
\]
where the last inequality follows from
$R-(d-c)(c-1)=r+\binom{d-c+1}{2}>r-1$. Thus $N>0$.

\medskip\noindent\textbf{Subcase 2.2.2.} $d=c+1$.

Here $R=c+r$ and $f(1)=(h+2)(\lambda^*-1)/(\lambda^*+1)<h+2$.
We first show that $(c-1)R-a^2-\sum_i k_i^2\ge r(c-r)-1$.
If $r=c$, this follows from $a^2+\sum_i k_i^2\le(c-1)R$.
Suppose now that $1\le r\le c-1$, so $R\le2(c-1)+1$.
Let $x_1\le\cdots\le x_p$ be the nondecreasing rearrangement of
$(a,k_1,\ldots,k_\eta)$, where $p=\eta+1\ge3$.
Let
$(y_1,\ldots,y_p)=
(\underbrace{0,\ldots,0}_{p-3},1,r,c-1).$
Then $1\le x_1\le x_p\le c-1$ and
$\sum_{i=1}^p x_i=\sum_{i=1}^p y_i=R$.
In particular, $x_p\le c-1=y_p$ and
\[
x_{p-1}+x_p
=R-\sum_{i=1}^{p-2}x_i
\le R-(p-2)\le R-1
=(c-1)+r=y_{p-1}+y_p.
\]
For $1\le i\le p-2$, we have
$\sum_{j=i}^p x_j\le R=\sum_{j=i}^p y_j$.
Note that $(x_1,\ldots,x_p)\prec(y_1,\ldots,y_p)$, since
$\sum_{i=1}^p x_i=\sum_{i=1}^p y_i=R$ and
$\sum_{j=i}^p x_j\le\sum_{j=i}^p y_j
\ (1\le i\le p).$
Hence, by Lemma~\ref{lemma7} with $\alpha=2$, we have
\[
a^2+\sum_i k_i^2
=\sum_{i=1}^p x_i^2
\le\sum_{i=1}^p y_i^2
=(c-1)^2+r^2+1.
\]
Consequently,
\[
\begin{aligned}
	(c-1)R-a^2-\sum_i k_i^2
	&\ge(c-1)R-(c-1)^2-r^2-1\\
	&=r(c-r)+c-r-2\\
	&\ge r(c-r)-1\ \text{(since $r\le c-1$)}.
\end{aligned}
\]
When $d=c+1$, we have $\binom{d-c+1}{2}=1$ and $d-r-1=c-r$. Substituting the preceding bound into (13) and using $f(1)<h+2$, we obtain
\[
\begin{aligned}
	N
	&>\lambda^*(1+h)-r(c-r)
	+(c-1)R-a^2-\sum_i k_i^2-f(1)\\
	&\ge\lambda^*(1+h)-r(c-r)+\bigl(r(c-r)-1\bigr)-f(1)\\
	&=\lambda^*(1+h)-1-f(1)\\
	&>(\lambda^*-1)h+\lambda^*-3\\
	&>0\ \text{(since $\lambda^*>c\ge3$)}.
\end{aligned}
\]
Thus, in Case~2, $N>0$ if $R<c$ or if $R>c$ and $\eta\ge2$.
In either case, (12) gives $\operatorname{tr}(P^{-1}W)<1$, and hence
$\lambda_1(\Lambda_{c,a,1}^{\eta})<\lambda^*$. When $R>c$ and $\eta=1$, the inequality
$\lambda_1(\Lambda_{c,a,1}^{1})<\lambda^*$ follows directly from Claim~\ref{claim9}.
This completes the proof.\qed

\begin{claim}\label{claim11}
	For every $\Lambda_{c,a,b}^{\eta}\in\mathcal F_{m,t}$ of the above form
	with $\eta\ge1$, $c\ge3$ and $b\ge2$, we have
	$\lambda_1(\Lambda_{c,a,b}^{\eta})<\rho^*=\rho(H_{d,r})$.
\end{claim}

\nopagebreak[4]
\noindent\emph{Proof.}
Set $h'=\rho^*+1-d$ and $R'=a+b+\sum_{i=1}^\eta k_i$.
Then $m-2=\binom c2+R'-1=\binom d2+r$.
Since $\eta\ge1$ and $2\le b\le a\le k_i\le c-1$
for every $1\le i\le\eta$, we have $R'\ge6$.
Thus
$\binom c2<m-2=\binom d2+r<\binom{d+1}{2}$,
which implies $c\le d$.
Moreover, $R'=c+1$ would imply
$m-2=\binom{c+1}{2}$, contrary to $1\le r\le d-1$.
Hence $R'\ne c+1$.
More precisely, $R'\le c$ implies $d=c$ and $r=R'-1$,
whereas $R'\ge c+2$ implies $d\ge c+1$.
By Lemma~\ref{lemma9}, $0<h'<1$ and $\rho^*>1$.
Order the vertices of $\Lambda_{c,a,b}^{\eta}$ as
$v_1,\ldots,v_c,u',u'',w_1,\ldots,w_\eta$. Then we have
\[
\rho^*I-A(\Lambda_{c,a,b}^{\eta})=
\begin{pmatrix}
	P&-\mathbf v_a&-\mathbf v_b&-B_0\\
	-\mathbf v_a^T&\rho^*&1&\mathbf0\\
	-\mathbf v_b^T&1&\rho^*&\mathbf0\\
	-B_0^T&\mathbf0&\mathbf0&\rho^*I_\eta
\end{pmatrix},
\]
where $P=(\rho^*+1)I_c-J_c$ and
$B_0=(\mathbf v_{k_1}\,\cdots\,\mathbf v_{k_\eta})$.
 Let $D$ be the principal block indexed by $u',u'',w_1,$ $\ldots,w_\eta$.
It is positive definite since its eigenvalues are $\rho^*-1$, $\rho^*+1$,
and $\rho^*$ with multiplicity $\eta$. Its Schur complement is
$P-W$, where $W=(\mathbf v_a\,\mathbf v_b\,B_0)D^{-1}
(\mathbf v_a\,\mathbf v_b\,B_0)^T$ is positive semidefinite and
\[
W=\frac1{\rho^*}\sum_i\mathbf v_{k_i}\mathbf v_{k_i}^T
+\frac{\rho^*(\mathbf v_a\mathbf v_a^T+\mathbf v_b\mathbf v_b^T)
	-\mathbf v_a\mathbf v_b^T-\mathbf v_b\mathbf v_a^T}{(\rho^*)^2-1}.
\]
As $\rho^*+1>c$, $P$ is positive definite. The matrix $Z=P^{-1/2}WP^{-1/2}$
is positive semidefinite, and $P^{-1/2}(P-W)P^{-1/2}=I_c-Z$.
Since $\rho(Z)\le\operatorname{tr}Z=\operatorname{tr}(P^{-1}W)$,
Lemma~\ref{lemma4} gives $\lambda_1(\Lambda_{c,a,b}^{\eta})<\rho^*$ if
$\operatorname{tr}(P^{-1}W)<1$.
Since $P^{-1}=\frac1{\rho^*+1}I_c+\frac1{(\rho^*+1)(\rho^*+1-c)}J_c$
and $\mathbf v_x^T\mathbf v_y=\min\{x,y\}$, we obtain
\[
\rho^*(\rho^*+1)(\rho^*+1-c)\operatorname{tr}(P^{-1}W)
=a^2+b^2+\sum_i k_i^2+(\rho^*+1-c)R'+g(a,b),
\]
where
\[
g(a,b)=\frac{(\rho^*+1-c)(a+b)+a^2+b^2-2\rho^*b(\rho^*+1-c+a)}
{(\rho^*)^2-1}.
\]
Since $a\le c-1\le d-1<\rho^*$, $b\le a$ and $\rho^*+1-c>0$,
$(\rho^*+1-c)(a+b)+a^2+b^2
\le2a(\rho^*+1-c+a)<2\rho^*b(\rho^*+1-c+a).$
Thus $g(a,b)<0$. It remains to show that $N>0$, where
\begin{equation}\tag{14}
	\begin{aligned}
		N&=\rho^*(\rho^*+1)(\rho^*+1-c)-(\rho^*+1-c)R'-a^2-b^2-\sum_i k_i^2-g(a,b)\\
		&=\rho^*(\rho^*+1)(\rho^*+1-c)
		\bigl(1-\operatorname{tr}(P^{-1}W)\bigr).
	\end{aligned}
\end{equation}

\medskip\noindent\textbf{Case 1.} $c=d$.

Here $R'=r+1\ge6$.
Since $a+\sum_i k_i\ge4$, we have $2\le b\le r-1$.
Thus
\[
\begin{aligned}
	a^2+b^2+\sum_i k_i^2
	&\le b^2+\left(a+\sum_i k_i\right)^2\\
	&=b^2+(r+1-b)^2\\
	&=(r-1)^2+4-2(b-2)(r-1-b)\\&\le(r-1)^2+4.
\end{aligned}
\]
By (4), $\rho^*(\rho^*+1)h'=r^2+rh'$.
Using $g(a,b)<0$ and $0<h'<1$ in (14) yields
\[
N>\rho^*(\rho^*+1)h'-h'(r+1)-(r-1)^2-4=2r-5-h'>0.
\]

\medskip\noindent\textbf{Case 2.} $c<d$.

Then $d\ge c+1$ and $\rho^*+1-c=d-c+h'$.
Since $2\le b\le a\le k_i\le c-1$ for every $1\le i\le \eta$, we have $
a^2+b^2+\sum_i k_i^2
\le(c-1)\left(a+b+\sum_i k_i\right)=(c-1)R'.$ From the edge count, we obtain
\begin{equation}\tag{15}
\begin{aligned}
R'&=(d-c)d-\binom{d-c+1}{2}+r+1\\
&=(d-c+1)(c-1)+\binom{d-c+2}{2}-(d-r)+1.
\end{aligned}
\end{equation}
Equation (4) gives $r-\rho^*h'=r(d-r)/(\rho^*+1)$.
Using this identity together with (15), we obtain
\[
\rho^*\bigl((\rho^*+1)(d-c+h')-R'\bigr)=\rho^*\left(\binom{d-c+1}{2}-1+(d-c)h'\right)-r(d-r-1).
\]
Moreover, the equation (14) yields
\begin{equation}\tag{16}
	\begin{aligned}N=\rho^*\bigl((\rho^*+1)(d-c+h')-R'\bigr)+(c-1)R'-a^2-b^2-\sum_i k_i^2-g(a,b).\end{aligned}
	\end{equation}

\medskip\noindent\textbf{Subcase 2.1.} $d=c+1$.

By the equation (15), $R'=c+r+1$. Let $x_1\le\cdots\le x_p$ be the nondecreasing
rearrangement of $(a,b,k_1,\ldots,k_\eta)$, where $p=\eta+2\ge3$.
Let $y_1\le\cdots\le y_p$ be the nondecreasing rearrangement of
$(c-1,r,2)$ together with $p-3$ zeros. Then
$2\le x_1\le x_p\le c-1$ and $
\sum_{i=1}^p x_i=\sum_{i=1}^p y_i=R'.$
In particular, $x_p\le c-1\le y_p$ and
$x_{p-1}+x_p=R'-\sum_{i=1}^{p-2}x_i
	\le R'-2(p-2)\le R'-2=(c-1)+r\le y_{p-1}+y_p.$
For $1\le i\le p-2$, we have
$\sum_{j=i}^p x_j\le R'=\sum_{j=i}^p y_j.$
Thus $(x_1,\ldots,x_p)\prec(y_1,\ldots,y_p)$.
Since both vectors are nonnegative, Lemma~\ref{lemma7} with
$\alpha=2$ gives
\[
a^2+b^2+\sum_i k_i^2
=\sum_{i=1}^p x_i^2
\le\sum_{i=1}^p y_i^2
=(c-1)^2+r^2+4.
\]
 For $2\le b\le a\le c-1$, we have
 \[
 \begin{aligned}
 	\frac{\partial g(a,b)}{\partial a}
 	&=\frac{\rho^*+1-c+2a-2\rho^*b}{(\rho^*)^2-1}
 	\le \frac{c-1-3\rho^*}{(\rho^*)^2-1}<0,\\
 	\frac{\partial g(a,b)}{\partial b}
 	&=\frac{(1-2\rho^*)(\rho^*+1-c)+2(b-\rho^*a)}
 	{(\rho^*)^2-1}<0.
 \end{aligned}
 \]
Consequently,
$-g(a,b)\ge -g(a,2)\ge -g(2,2)
	=\frac{4(3+h')}{\rho^*+1}=\frac{4(3+h')}{c+1+h'}>\frac{12}{c+1+h'}>\frac{12}{c+2}.$
Here $0<h'<1$ and $\rho^*+1=c+1+h'$. By (16), we obtain
\[
\begin{aligned}
	N&=\rho^*h'-r(c-r)+(c-1)R'-a^2-b^2-\sum_i k_i^2-g(a,b)\\
	&\ge\rho^*h'+2c-r-6-g(a,b)
	>\rho^*h'+2c-r-6+\frac{12}{c+2}.
\end{aligned}
\]
If $c\ge4$, then $r\le c$ gives
$N>\rho^*h'+\frac{c(c-4)}{c+2}>0$.
If $c=3$, then all parts equal $2$, so $R'=4+r$ is even and $r=2$.
The same bound yields $N>\rho^*h'-2+12/5>0$.

\medskip\noindent\textbf{Subcase 2.2.} $d\ge c+2$.
 
By the equation (4), $\rho^*(\rho^*+1)h'=r(h'+r)$. Hence
\[
\begin{aligned}
	h'\bigl((\rho^*+1)^2-d+r\bigr)
	&=\rho^*(\rho^*+1)h'+h'(\rho^*+1-d+r)\\
	&=r(h'+r)+h'(h'+r)\\
	&=(h'+r)^2.
\end{aligned}
\]
Since $\rho^*+1>d$, $(\rho^*+1)^2-d+r$ is positive.
Using $h'=\rho^*+1-d$, we obtain
$
h'=\frac{(\rho^*+1-d+r)^2}{(\rho^*+1)^2-d+r}.
$
Equation (4) also gives
$
\rho^*h'=\frac{r(h'+r)}{\rho^*+1}$ and $
r-\rho^*h'=\frac{r(d-r)}{\rho^*+1}.$
Substituting the expression for $h'$, we obtain
\[
\frac{r}{\rho^*+1}
=\frac{\rho^*(\rho^*+1-d+r)}{(\rho^*+1)^2-d+r}.
\]
Consequently,
\[
\begin{aligned}
	\rho^*-r-\frac{r(d-r)}{\rho^*+1}
	&=\rho^*-\frac{r}{\rho^*+1}(\rho^*+1+d-r)\\
	&=\rho^*-
	\frac{\rho^*\bigl((\rho^*+1)^2-(d-r)^2\bigr)}
	{(\rho^*+1)^2-d+r}\\
	&=\frac{(d-r)(d-r-1)\rho^*}{(\rho^*+1)^2-d+r}.
\end{aligned}
\]
Using $\rho^*-r=d-r+h'-1$ and $r-\rho^*h'=r(d-r)/(\rho^*+1)$,
we obtain
\[
\begin{aligned}
	\rho^*\bigl((\rho^*+1)(d-c+h')-R'\bigr)
	&=\left(\binom{d-c+2}{2}-1-(d-r)\right)r\\
	&+\frac{(d-c-2)(d-c+1)}2(d-r+h'-1)\\
	&+\frac{(d-c)(d-r)(d-r-1)\rho^*}{(\rho^*+1)^2-d+r}.
\end{aligned}
\]
If $d-r<\binom{d-c+2}{2}$, all terms on the right are nonnegative.
Thus $N>0$ by  $a^2+b^2+\sum_i k_i^2\le(c-1)R'$
and $g(a,b)<0$.
It remains to consider $d-r\ge\binom{d-c+2}{2}$.
Write $d-r=\binom{d-c+2}{2}+j$ with $j\ge0$, and let
$z=c-j=r+\binom{d-c+1}{2}+1$. Then \begin{equation}\tag{17}
R'=(d-c+1)(c-1)-j+1=(d-c)(c-1)+z.
\end{equation}
In the expansion of $\rho^*\bigl((\rho^*+1)(d-c+h')-R'\bigr)$ above,
the first term is $-(j+1)r$ and the other two terms are nonnegative.
Hence
$
\rho^*\bigl((\rho^*+1)(d-c+h')-R'\bigr)\ge-(j+1)r.
$
In view of (16) and $z-r=\binom{d-c+1}{2}+1\ge4$, it suffices to show that
\[(c-1)R'-a^2-b^2-\sum_i k_i^2-g(a,b)>(j+1)z-2.\]
Let $y_1,\ldots,y_p$ be positive integers at most $c-1$ with
sum $q(c-1)+u$, where $q$ and $u$ are integers with $q\ge0$
and $0\le u<c-1$.
Without loss of generality, assume that $y_1\le\cdots\le y_p$.
Since $q(c-1)+u\le p(c-1)$, we have $q\le p$, with equality
only if $u=0$.
Let $(x_1,\ldots,x_p)$ be the nondecreasing vector with $q$ entries
equal to $c-1$, one entry equal to $u$ if $u>0$, and all remaining
entries equal to zero.
Then $\sum_{i=1}^p y_i=\sum_{i=1}^p x_i=q(c-1)+u$.
For $1\le i\le p$, if $p-i+1\le q$, then
$\sum_{\ell=i}^p y_\ell\le(p-i+1)(c-1)=\sum_{\ell=i}^p x_\ell,
$
since the last $q$ entries of $(x_1,\ldots,x_p)$ are all $c-1$.
If $p-i+1\ge q+1$, then
$\sum_{\ell=i}^p y_\ell\le q(c-1)+u=\sum_{\ell=i}^p x_\ell,$
since $x_i,\ldots,x_p$ contain all the nonzero entries of
$(x_1,\ldots,x_p)$.
Thus $(y_1,\ldots,y_p)\prec(x_1,\ldots,x_p)$.
Since both vectors are nonnegative, Lemma~\ref{lemma7} with
$\alpha=2$ gives
\begin{equation}\tag{18}
	\sum_{i=1}^p y_i^2\le\sum_{i=1}^p x_i^2=q(c-1)^2+u^2.
\end{equation}
\medskip\noindent\textbf{Subcase 2.2.1.} $b<z$.

By the equation (17), $a+\sum_i k_i=R'-b=(d-c)(c-1)+(z-b)$, where
$0<z-b<c-1$. Applying (18) to $a,k_1,\ldots,k_\eta$
and adding $b^2$, we obtain
\[
a^2+b^2+\sum_i k_i^2\le(d-c)(c-1)^2+(z-b)^2+b^2.
\]
Since $b\ge1$ and $z-b\ge1$, we have
$b(z-b)=z-1+(b-1)(z-b-1)\ge z-1$. Using $R'=(d-c)(c-1)+z$,
$c-1-z=j-1$ and $g(a,b)<0$, we get
\[
\begin{aligned}
	&(c-1)R'-a^2-b^2-\sum_i k_i^2-g(a,b)\\
	&\ge(c-1)z-(z-b)^2-b^2-g(a,b)\\
	&=(j-1)z+2b(z-b)-g(a,b)\\
	&\ge(j+1)z-2-g(a,b)\\
	&>(j+1)z-2.
\end{aligned}
\]
\medskip\noindent\textbf{Subcase 2.2.2.} $b\ge z$.

Since $a,b\le c-1$ and $\rho^*>2$, we have
$b(\rho^*-c+b-1)\le(c-1)(\rho^*-2)$. Also,
$\rho^*-(c-1)=d-c+h'>1$ gives $\rho^*(c-1)<(\rho^*)^2-1$. Then
\[
\begin{aligned}
	-g(a,b)
	&=-\frac{(\rho^*+1-c)(a+b)+a^2+b^2-2\rho^*b(\rho^*+1-c+a)}
	{(\rho^*)^2-1}\\
	&=2b-\frac{\rho^*a+b(\rho^*-c+b-1)
		+(c-1-a)(2\rho^*b-a)}{(\rho^*)^2-1}\\
	&\ge 2b-\frac{2(c-1)}{\rho^*+1}
	-\frac{2\rho^*(c-1)(c-1-a)}{(\rho^*)^2-1}\\
	&>2b-2-2(c-1-a).
\end{aligned}
\]
If $a>z$, then the equation (17) gives
$b+\sum_i k_i=R'-a=(d-c-1)(c-1)+(c-1+z-a)$, where
$z\le c-1+z-a\le c-2$. Applying (18) to $b,k_1,\ldots,k_\eta$
and adding $a^2$, we obtain
\[
a^2+b^2+\sum_i k_i^2
\le(d-c-1)(c-1)^2+(c-1+z-a)^2+a^2.
\]
Since $R'=(d-c)(c-1)+z$,
$c-1-z=j-1$, and $a-z\ge1$, we get
\[
\begin{aligned}
	&(c-1)R'-a^2-b^2-\sum_i k_i^2-g(a,b)\\
	&\ge(c-1)^2+(c-1)z-(c-1+z-a)^2-a^2-g(a,b)\\
	&=(j-1)z+2(c-1-a)(a-z)-g(a,b)\\
	&\ge(j-1)z+2(c-1-a)-g(a,b)\\
	&>(j-1)z+2b-2\\
	&\ge(j+1)z-2.
\end{aligned}
\]
If $a=z$, then $b=z$ since $z\le b\le a$. By the equation (17),
$\sum_i k_i=R'-2z=(d-c-1)(c-1)+(c-1-z)$, where
$0\le c-1-z<c-1$. Applying (18) to $k_1,\ldots,k_\eta$
and adding $a^2+b^2=2z^2$, we obtain
\[
a^2+b^2+\sum_i k_i^2
\le(d-c-1)(c-1)^2+(c-1-z)^2+2z^2.
\]
Since $z\ge1$ and $a=b=z$, we get
\[
\begin{aligned}
	&(c-1)R'-a^2-b^2-\sum_i k_i^2-g(a,b)\\
	&\ge(c-1)^2+(c-1)z-(c-1-z)^2-2z^2-g(a,b)\\
	&=(j-1)z+2z(c-1-z)-g(a,b)\\
	&\ge(j-1)z+2(c-1-a)-g(a,b)\\
	&>(j-1)z+2z-2\\
	&=(j+1)z-2.
\end{aligned}
\]
The two subcases therefore give
$N>-(j+1)r+(j+1)z-2
=(j+1)\left(\binom{d-c+1}{2}+1\right)-2>0$,
where the last inequality follows from $j\ge0$ and $d-c\ge2$.
Thus $N>0$ in all cases. By (14), $\operatorname{tr}(P^{-1}W)<1$,
and consequently $\lambda_1(\Lambda_{c,a,b}^{\eta})<\rho^*$. This proves the claim.\qed

If $F\not\cong(K_{n-2},+)$, then by Claim~\ref{claim8},
$\widetilde\Gamma$ is switching isomorphic to a signed graph
$\Lambda_{c,a,b}^{\eta}$ with $\eta\ge1$ and $1\le b\le a\le k_i\le c-1$
for $1\le i\le\eta$. Thus $c\ge2$.
If $b=1$, Claim~\ref{claim10} gives $\lambda<\lambda^*$, contrary to
extremality. If $b\ge2$, then $c\ge a+1\ge b+1\ge3$, so
Claim~\ref{claim11} and Lemma~\ref{lemma9} give
$
\lambda_1(\widetilde\Gamma)<\rho(H_{d,r})<\lambda_1(\Gamma_{d,r,1}),$
contrary to extremality.
Therefore $F\cong(K_{n-2},+)$. Let $c=|V(F)|$. Since $T\subseteq S$ by
Claim~\ref{claim7}, we may label the vertices of $F$ so that
$T=\{v_1,\ldots,v_b\}$ and $S=\{v_1,\ldots,v_a\}$. It follows that
$\widetilde\Gamma$ is switching isomorphic to $\Gamma_{c,a,b}$, where $1\le b\le a\le c$,
$m=\binom c2+a+b+1$ and either $b\le t-2$ or $a\le2t-3$.
Thus $\widetilde\Gamma$ belongs, up to switching isomorphism, to the family in
Lemma~\ref{lemma12}. This family is contained in
$\mathcal F_{m,t}$ and contains a graph of index $\lambda$, so its
maximum index is also $\lambda$. Parts (i) and (ii) of Lemma~\ref{lemma12} therefore give
all extremal graphs for $r\ge1$ up to switching isomorphism and
isolated vertices. This proves (ii) and (iii) and completes the
proof of Theorem~\ref{thm1}.\qed

\section*{Acknowledgement}
Generative-AI assistance was used in 
checking algebraic identities and preparing the exposition.


\begin{thebibliography}{99}
\bibitem{BelardoSurvey}
F. Belardo, S. M. Cioab\u{a}, J. H. Koolen and J. Wang,
Open problems in the spectral theory of signed graphs,
\emph{Art Discrete Appl. Math.} \textbf{1} (2018), \#P2.10.

\bibitem{BrouwerHaemers}
A. E. Brouwer and W. H. Haemers,
\emph{Spectra of Graphs}, Springer, New York, 2012.

\bibitem{BrualdiHoffman}
R. A. Brualdi and A. J. Hoffman,
On the spectral radius of $(0,1)$-matrices,
\emph{Linear Algebra Appl.} \textbf{65} (1985), 133-146.

\bibitem{BrunettiStanic}
M. Brunetti and Z. Stani\'c,
Unbalanced signed graphs with extremal spectral radius or index,
\emph{Comput. Appl. Math.} \textbf{41} (2022), 118.

\bibitem{ChenYuan}
F. Chen and X. Yuan,
Tur\'an problem for $\mathcal K_4^-$-free signed graphs,
\emph{Appl. Math. Comput.} \textbf{477} (2024), 128814.

\bibitem{Courant}
R. Courant,
\"Uber die Eigenwerte bei den Differentialgleichungen der mathematischen Physik,
\emph{Math. Z.} \textbf{7} (1920), 1-57.

\bibitem{FangLinZhai}
L. Fang, H. Lin and M. Zhai,
Stable structure and extremal eigenvalues of degenerate Tur\'an problems,
\emph{Discrete Math.} \textbf{349} (2026), 115299.

\bibitem{Fischer}
E. Fischer,
\"Uber quadratische Formen mit reellen Koeffizienten,
\emph{Monatsh. Math. Phys.} \textbf{16} (1905), 234-249.

\bibitem{Friedland85}
S. Friedland,
The maximal eigenvalue of $0$-$1$ matrices with prescribed number of ones,
\emph{Linear Algebra Appl.} \textbf{69} (1985), 33-69.

\bibitem{Friedland88}
S. Friedland,
Bounds on the spectral radius of graphs with $e$ edges,
\emph{Linear Algebra Appl.} \textbf{101} (1988), 81-86.

\bibitem{FurediSimonovits}
Z. F\"uredi and M. Simonovits,
The history of degenerate (bipartite) extremal graph problems,
in \emph{Erd\H{o}s Centennial}, Bolyai Soc. Math. Stud. 25,
Springer, 2013, 169-264.

\bibitem{GhorbaniMajidi}
E. Ghorbani and A. Majidi,
Signed graphs with maximal index,
\emph{Discrete Math.} \textbf{344} (2021), 112463.

\bibitem{Harary}
F. Harary,
On the notion of balance of a signed graph,
\emph{Michigan Math. J.} \textbf{2} (1953-1954), 143-146.

\bibitem{HornJohnson}
R. A. Horn and C. R. Johnson,
\emph{Matrix Analysis}, 2nd ed., Cambridge University Press,
Cambridge, 2013.

\bibitem{KoledinStanic}
T. Koledin and Z. Stani\'c,
Connected signed graphs of fixed order, size, and number of negative edges
with maximal index,
\emph{Linear Multilinear Algebra} \textbf{65} (2017), 2187-2198.

\bibitem{LinNingWu}
H. Lin, B. Ning and B. Wu,
Eigenvalues and triangles in graphs,
\emph{Combin. Probab. Comput.} \textbf{30} (2021), 258-270.

\bibitem{NikiforovC4}
V. Nikiforov,
The maximum spectral radius of $C_4$-free graphs of given order and size,
\emph{Linear Algebra Appl.} \textbf{430} (2009), 2898-2905.

\bibitem{NikiforovKST}
V. Nikiforov,
A contribution to the Zarankiewicz problem,
\emph{Linear Algebra Appl.} \textbf{432} (2010), 1405-1411.

\bibitem{QinLi}
M. Qin and D. Li,
Spectral Tur\'an problem for $\mathcal K_{3,3}^{-}$-free signed graphs,
arXiv:2508.05500 (2025).

\bibitem{Rowlinson}
P. Rowlinson,
On the maximal index of graphs with a prescribed number of edges,
\emph{Linear Algebra Appl.} \textbf{110} (1988), 43-53.

\bibitem{Stanic2018}
Z. Stani\'c,
Perturbations in a signed graph and its index,
\emph{Discuss. Math. Graph Theory} \textbf{38} (2018), 841-852.

\bibitem{Stanic}
Z. Stani\'c,
Bounding the largest eigenvalue of signed graphs,
\emph{Linear Algebra Appl.} \textbf{573} (2019), 80-89.

\bibitem{WangPengHou}
D. Wang, K. Peng and Y. Hou,
On the maximal index of unbalanced signed graphs with a prescribed number of edges,
\emph{Discrete Math.} \textbf{349} (2026), 114871.

\bibitem{WangHouLi}
D. Wang, Y. Hou and D. Li,
Extremal results for $C_3^-$-free signed graphs,
\emph{Linear Algebra Appl.} \textbf{681} (2024), 47-65.

\bibitem{WangHouHuang}
J. Wang, Y. Hou and X. Huang,
Tur\'an problem of signed graph for negative odd cycle,
\emph{Discrete Appl. Math.} \textbf{362} (2025), 157-166.

\bibitem{WangBelardo}
Y. Wang and F. Belardo,
The largest eigenvalue of $\mathcal K_{s,t}^{-}$-free unbalanced signed graphs,
arXiv:2612.04468 (2026).

\bibitem{WangLin}
Y. Wang and H. Lin,
The largest eigenvalue of $\mathcal C_k^-$-free signed graphs,
\emph{Discrete Appl. Math.} \textbf{372} (2025), 164-172.

\bibitem{XiongHou}
Z. Xiong and Y. Hou,
Extremal results for $\mathcal K_{r+1}^-$-free unbalanced signed graphs,
\emph{Ars Combin.} \textbf{161} (2024), 61-73.

\bibitem{YangLiChen}
Z. Yang, D. Li and Y. Chen,
On the maximal index of $C_4^-$-free unbalanced signed graphs of prescribed size,
arXiv:2610.30881 (2026).

\bibitem{Zaslavsky}
T. Zaslavsky,
Signed graphs,
\emph{Discrete Appl. Math.} \textbf{4} (1982), 47-74.

\bibitem{ZaslavskyMatrices}
T. Zaslavsky,
Matrices in the theory of signed simple graphs,
in \emph{Advances in Discrete Mathematics and Applications: Mysore, 2008},
Ramanujan Mathematical Society, Mysore, 2010, 207-229.

\bibitem{ZhaiLinShu}
M. Zhai, H. Lin and J. Shu,
Spectral extrema of graphs with fixed size: Cycles and complete bipartite graphs,
\emph{European J. Combin.} \textbf{95} (2021), 103322.

\bibitem{XiongHouCycles}
Z. Xiong and Y. Hou,
Maxima of the index: forbidden unbalanced cycles,
arXiv:2311.15321 (2023).
\end{thebibliography}
\end{document}